\documentclass[12pt,a4paper]{amsart}
    \usepackage{amssymb,color,currfile,pdfpages}
    
    \usepackage[english]{babel}
    \usepackage{verbatim,here}
    \usepackage[T1]{fontenc}
    \usepackage{epstopdf}
    \usepackage{floatflt,graphicx}
    \usepackage{color,xcolor}
    \usepackage{orcidlink}
    \usepackage{hyperref}
    \usepackage{subcaption}
    \usepackage{url}

    \usepackage{enumerate}
    \usepackage{animate}
    \usepackage{a4wide}
    \usepackage{amsmath,amssymb}
    \usepackage{amsthm}
    \usepackage{float}
    \usepackage{booktabs}
    \usepackage{algorithm}
    \usepackage{algpseudocode}
    \usepackage{tikz}
    \usetikzlibrary{calc, math, angles}
    \usetikzlibrary{decorations.pathreplacing,calligraphy, positioning}
    
    \theoremstyle{remark}
    
    \newcounter{minutes}
    \divide\time by 60
    \newcounter{hours}
    \multiply\time by 60 \addtocounter{minutes}{-\time}
    \newcommand{\bea}{\addtocounter{num}{1}\begin{eqnarray}}  
    \newcommand{\eea}{\end{eqnarray}}
    \dedicatory{}
    \commby{}
    \theoremstyle{plain}
    \newtheorem{thm}[equation]{Theorem}
    \newtheorem{cor}[equation]{Corollary}
    \newtheorem{lem}[equation]{Lemma}
    \newtheorem{example}[equation]{Example}
    \newtheorem{prop}[equation]{Proposition}

    \theoremstyle{definition}
    \newtheorem{defn}[equation]{Definition}
    \theoremstyle{remark}
    \newtheorem{rem}[equation]{Remark}

    \newtheorem{nonsec}[equation]{}
    \numberwithin{equation}{section}
    
    \newcommand{\beq}{\begin{equation}}
    \newcommand{\eeq}{\end{equation}}
    \newcommand{\ben}{\begin{enumerate}}
    \newcommand{\een}{\end{enumerate}}
    \newcommand{\bequu}{\begin{eqnarray*}}
    \newcommand{\eequu}{\end{eqnarray*}}
    \newcommand{\bequ}{\begin{eqnarray}}
    \newcommand{\eequ}{\end{eqnarray}}
    
    \newcommand{\C}{\mathbb{C}}

    \newcommand{\RR}{\mathbb{R}^2}

    \newcommand{\dist}{\operatorname{dist}}
    \newcommand{\Med}{\operatorname{Med}}

    \newcommand{\cG}{\mathcal G}
    
    \renewcommand{\Im}{{ \rm Im}\,}
    \renewcommand{\Re}{{ \rm Re}\,}
    
    \newcommand{\ed}{\delta} % Euclidean distance to boundary
    \newcommand{\bisec}{\mathcal{M}_\alpha} % bisector of angle domain
    
\begin{document}
    \thispagestyle{empty}
    \def\thefootnote{}

    \title[Geodesic Equations and Quasihyperbolic Geodesics]{Geodesic Equations and Quasihyperbolic Geodesics}
    
    \author[S. Gao]{Shuliang Gao \orcidlink{0009-0000-5819-1717}}
    \address{ Department of Mathematics with Computer Science, Guangdong Technion - Israel Institute of Technology, 241 Daxue Road, Jinping District, Shantou, Guangdong 515063, People's Republic of China and Department of Mathematics, Technion - Israel Institute of Technology, Haifa 32000, Israel
    \newline
    \href{https://orcid.org/0009-0000-5819-1717}{{\tt https://orcid.org/0009-0000-5819-1717}}
    }
    \email{gao09228@gtiit.edu.cn}
    
    \author[A. Hakanen]{Anni Hakanen \orcidlink{0000-0001-7473-2456}}
    \address{Turku Collegium for Science, Medicine and Technology (TCSMT), University of Turku, Finland and Department of Mathematics and Statistics, University of Turku, Finland\newline
    \href{https://orcid.org/0000-0002-1734-8228}{{\tt https://orcid.org/0000-0001-7473-2456}}
    }
    \email{anehak@utu.fi; ahakanen@outlook.com}
    
    \author[A. Rasila]{Antti Rasila$^{*}$  \orcidlink{0000-0003-3797-942X}}
    \address{
    Department of Mathematics with Computer Science, Guangdong Technion - Israel Institute of Technology, 241 Daxue Road, Jinping District, Shantou, Guangdong 515063, People's Republic of China and Department of Mathematics, Technion - Israel Institute of Technology, Haifa 32000, Israel\newline
    \href{https://orcid.org/0000-0003-3797-942X}{{\tt https://orcid.org/0000-0003-3797-942X}}
    }
    \email{antti.rasila@iki.fi; antti.rasila@gtiit.edu.cn}
    
    \author[M. Vuorinen]{Matti Vuorinen \orcidlink{0000-0002-1734-8228}}
    \address{Department of Mathematics and Statistics,
    University of Turku, Finland\newline
    \href{https://orcid.org/0000-0002-1734-8228}{{\tt https://orcid.org/0000-0002-1734-8228}}
    }
    \email{vuorinen@utu.fi}

    \date{\today}
    
    \begin{abstract}
  We study the quasihyperbolic metric and its geodesics on planar domains using geodesic equations. Starting from the Christoffel symbols, we derive a system of differential equations and a boundary value problem that describe quasihyperbolic geodesics. We use this setting to study geodesics on special planar domains: radially symmetric domains, strips, and angle domains. Several formulas and other results are obtained for geodesics on the strip domain and on angle domains. We obtain two quasi-isometries, between angle domains and strip domains, the second leads to a structure-preserving correspondence of geodesics.
    \end{abstract}
    
    %%%%%%%%%%%%%%%%%%%%%%%%%%%%%%%%%%%%%
    
    \maketitle

    \phantomsection
    \footnotetext{${}^*$ Corresponding author. 
    
    MATLAB source code for this paper is available from:\\ \href{https://github.com/arasila/quasihyperbolic_geodesics}{{\tt https://github.com/arasila/quasihyperbolic\_geodesics}}
    }
    \makeatletter
    
    \makeatother

    %%%%%%%%%%%%%%%%%%%%%%%%%%%%%%%%%%%%%
    %%%%%%%%%%%%%%%%%%%%%%%%%%%%%%%%%%%%%
    %%%%%%%%%%%%%%%%%%%%%%%%%%%%%%%%%%%%%
    
    \section{Introduction}

    Quasihyperbolic metrics, first introduced by Gehring and his students Osgood and Palka in the 1970s, are a fundamental tool in geometric function theory, in particular for dimensions $n\ge3$. Properties of geodesics of these metrics have been studied from a geometric point of view from 1980s, for example, smoothness of geodesics it was proved in \cite{Martin1985}, and the result was later generalized to the Banach space setting in \cite{RasilaTalponen2014}. Further results on quasihyperbolic metrics have been established in \cite{KlenRasilaTalponen2017,Linden,MartioVaisala2011,RasilaTalponen2014,RasilaTalponenZhang2018,vaisala2005quasihyperbolic}, and very recently in \cite{IkonenPandey2026}. In particular, the questions like bifurcation of geodesics were observed and studied in~\cite{KlenRasilaTalponen2017}.
    
    Despite significant theoretical interest in properties of these metrics, there are few settings where quasihyperbolic distance or geodesics can be determined analytically. Notable examples are angle domains, studied in \cite{Linden}. This points to the need to develop numerical methods for studying this topic. Our first attempt to investigate this topic was the paper \cite{gao2026shortest}, where we studied quasihyperbolic geodesics on plane domains by using a version of Dijkstra's algorithm running on a graph derived from a discretization of the domain. Even though this kind of algorithm is very general, its computational demand is high, which limits its applicability to the cases where the geometry is complicated and in dimensions higher than two. This is the main motivation for our attempt to find a more efficient approach.

    In this paper, we study quasihyperbolic metric through analysis of the density function as a surface and through application of concepts from surface theory such as geodesic equations. This approach is less general than the one taken in \cite{gao2026shortest}, but it is expected to lead to more efficient computational methods through numerical solution of boundary value problems arising from the geodesic equations. An obvious limitation of this approach arises from the fact that the quasihyperbolic density is not always differentiable on the whole domain, because of the geometry of the boundary.
    
    From the viewpoint of Riemannian surface theory, deriving geodesic equations of quasihyperbolic metrics provides an attractive theoretical framework. Geodesics are then naturally described by the Christoffel symbols. This reduces the problem of finding a geodesic to a boundary value problem involving a system of second-order ODEs, which can be solved numerically by using highly efficient ODE methods leading to much improved accuracy and reduced computational load. It also opens an interesting theoretical perspective on the topic. In particular, this approach allows us to derive explicit formulas for quasihyperbolic geodesics for some specific domains.

    In this paper we mainly develop foundations of this methodology as well as use it in studying interesting questions of theoretical nature. Our plan is to continue this research in another paper, where our aim is to demonstrate computational efficiency of an algorithm derived from this methodology and demonstrate its applications in planar and spatial settings.

    \section{Preliminaries}
    \begin{nonsec}{\bf Quasihyperbolic metric as a conformal metric.}
    Let $\Omega \subsetneq \mathbb{R}^n$ be a domain, and let
    \[
    \ed(z)=\operatorname{dist}(z,\partial\Omega)
    \]
    denote the Euclidean distance from $z\in\Omega$ to the boundary of $\Omega$.
    The \emph{quasihyperbolic metric} $k_\Omega$ is defined by
    \begin{equation}\label{eq:qh-metric-def}
    k_\Omega(p,q)
    =
    \inf_{\gamma}
    \int_{\gamma}
    \frac{|dz|}{\ed(z)},
    \end{equation}
    where the infimum is taken over all rectifiable curves $\gamma\subset\Omega$ joining $p$ and $q$.
    
    This is precisely the distance function associated with the conformal density
    \begin{equation}\label{eq:qh-density}
    \lambda(z)=\frac{1}{\ed(z)},
    \end{equation}
    in the sense of \cite[Definition~2.3.1]{jost2006compact}: for a rectifiable curve $\gamma$ its length is
    \[
    \ell_{k_\Omega}(\gamma)
    =
    \int_{\gamma}\lambda(z)\,|dz|
    =
    \int_{\gamma}\frac{|dz|}{\ed(z)},
    \]
    and the induced distance is the infimum of $\ell_{k_\Omega}(\gamma)$ over all curves joining $p$ and $q$ \cite[\S2.3]{jost2006compact}. Equivalently, its infinitesimal length element is
    \[
    ds=\frac{|dz|}{\ed(z)}.
    \]
    Away from the singular set of $\ed$, this density defines a genuine Riemannian metric which is conformal to the Euclidean metric.
    \end{nonsec}
    
    \begin{nonsec}{\bf Christoffel symbols in two dimensions.}
    In local coordinates, a Riemannian metric $g$ on a plane domain has the form
    \begin{equation}\label{eq:general-2d-metric}
    g=g_{ij}\,dx^i\,dx^j ,
    \end{equation}
    where \((g_{ij}(z))\) is a symmetric positive definite \(2\times2\) matrix
of \(C^1\) functions of \(z\)  \cite[pp.~327--328]{lee2013smooth}. Only
the first derivatives of the \(g_{ij}\) enter the Christoffel symbols below. We write $z=(x,y)$, with $x^1=x$ and $x^2=y$, and let
    \[
    \overline{g}=(dx^1)^2+(dx^2)^2=(dx)^2+(dy)^2
    \]
    be the Euclidean metric of $\mathbb{R}^2$. Since $(g_{ij})$ is positive definite, it is invertible at
    every point, and the \emph{inverse metric} $(g^{ij})$ is defined by
    $g^{ij}g_{jk}=\mathbf{1}^i_k$ (where $\mathbf{1}=(\mathbf{1}^i_k)$ denotes the $2 \times 2$ identity matrix); cf.\ \cite[p.~342]{lee2013smooth}.
    
    On an open subset \(U\) of \(\Omega\) on which \(\ed\) is of class
\(C^{1,1}\), the quasihyperbolic metric \(k_\Omega\) defined in
\eqref{eq:qh-metric-def} is induced by the metric
\(\lambda^2\overline{g}\), which is conformal to \(\overline{g}\) with
conformal factor \(\lambda^2=1/\ed^2\), i.e.
\begin{equation}\label{eq:2d-metric}
ds^2=\lambda^2\bigl((dx)^2+(dy)^2\bigr)=\lambda^2\,\overline{g} .
\end{equation}
We write $g_\Omega := \lambda^2 \overline{g}$ for this metric and $k_\Omega$ for the induced distance. For other domains we use $g_{S_h}$, $k_{S_h}$, etc.
    Comparing \eqref{eq:general-2d-metric} for $g=g_\Omega$ with \eqref{eq:2d-metric}, we see that $(g_{ij})=\lambda^2\mathbf{1}$, i.e.
    \[
    g_{xx}=g_{yy}=\lambda^2,
    \qquad
    g_{xy}=g_{yx}=0 .
    \]
    Since $\lambda>0$ on $\Omega$, the positive definiteness of $\overline{g}$ is
    inherited by $g_\Omega$, and its inverse is given by
    \[
    g^{xx}=g^{yy}=\frac{1}{\lambda^2},
    \qquad
    g^{xy}=g^{yx}=0.
    \]
    
    For a general two-dimensional metric $(g_{ij})_{i,j=1,2}$, the Christoffel symbols are given by the formula \cite[Eq.~(2.3.A.10)]{jost2006compact}:
    \begin{equation}\label{eq:general-christoffel}
    \Gamma_{jk}^i(x)
    =
    \frac12\sum_{l=1}^2 g^{il}(x)
    \left(
    \frac{\partial}{\partial x^k}g_{jl}(x)
    +\frac{\partial}{\partial x^j}g_{kl}(x)
    -\frac{\partial}{\partial x^l}g_{jk}(x)
    \right),
    \qquad i,j,k\in\{1,2\},
    \end{equation}
    where $(g^{il})$ denotes the inverse matrix of $(g_{il})$. These are exactly the coefficients appearing in the geodesic equation
    $\ddot\gamma^i+\sum_{j,k}\Gamma_{jk}^i\dot\gamma^j\dot\gamma^k=0$ of \cite[Eq.~(2.3.A.9)]{jost2006compact}.
    
    We now specialize \eqref{eq:general-christoffel} to the conformal metric $g= g_\Omega = \lambda^2 \overline{g}$, whose component matrix is $(g_{ij})=\lambda^2\mathbf{1}$. Since
    \[
    \partial_x g_{xx}=\partial_x g_{yy}=2\lambda\partial_x \lambda,
    \qquad
    \partial_y g_{xx}=\partial_y g_{yy}=2\lambda\partial_y \lambda,
    \qquad
    \partial_x g_{xy}=\partial_y g_{xy}=0,
    \]
    and $g^{xy}=g^{yx}=0$, we obtain, for instance,
    \[
    \Gamma_{xx}^x
    =
    \frac12 g^{xx}\bigl(\partial_x g_{xx}+\partial_x g_{xx}-\partial_x g_{xx}\bigr)
    =
    \frac12\cdot\frac{1}{\lambda^2}\cdot 2\lambda\partial_x \lambda
    =
    \frac{\partial_x \lambda}{\lambda},
    \]
    and the remaining symbols are computed analogously from \eqref{eq:general-christoffel}. The nonvanishing Christoffel symbols are therefore
    \begin{equation}\label{eq:2d-christoffel-lambda}
    \Gamma_{xx}^x=\frac{\partial_x \lambda}{\lambda},
    \qquad
    \Gamma_{xy}^x=\Gamma_{yx}^x=\frac{\partial_y \lambda}{\lambda},
    \qquad
    \Gamma_{yy}^x=-\frac{\partial_x \lambda}{\lambda},
    \end{equation}
    and
    \begin{equation}\label{eq:2d-christoffel-lambda-2}
    \Gamma_{xx}^y=-\frac{\partial_y \lambda}{\lambda},
    \qquad
    \Gamma_{xy}^y=\Gamma_{yx}^y=\frac{\partial_x \lambda}{\lambda},
    \qquad
    \Gamma_{yy}^y=\frac{\partial_y \lambda}{\lambda}.
    \end{equation}
    
    Since
    \(
    \lambda=\frac{1}{\ed},
    \)
    we have
    \(
    \frac{\partial_x \lambda}{\lambda}=-\frac{\partial_x \ed}{\ed},
    \frac{\partial_y \lambda}{\lambda}=-\frac{\partial_y \ed}{\ed}.
    \)
    Therefore the Christoffel symbols of the quasihyperbolic metric are
    \begin{equation}\label{eq:2d-christoffel-delta}
    \Gamma_{xx}^x=-\frac{\partial_x \ed}{\ed},
    \qquad
    \Gamma_{xy}^x=\Gamma_{yx}^x=-\frac{\partial_y \ed}{\ed},
    \qquad
    \Gamma_{yy}^x=\frac{\partial_x \ed}{\ed},
    \end{equation}
    and
    \begin{equation}\label{eq:2d-christoffel-delta-2}
    \Gamma_{xx}^y=\frac{\partial_y \ed}{\ed},
    \qquad
    \Gamma_{xy}^y=\Gamma_{yx}^y=-\frac{\partial_x \ed}{\ed},
    \qquad
    \Gamma_{yy}^y=-\frac{\partial_y \ed}{\ed}.
    \end{equation}
    \end{nonsec}
    
    \begin{nonsec}{\bf Geodesic equations in two dimensions.}
    Let $\gamma(t)=(x(t),y(t))$ be a geodesic of the quasihyperbolic metric. Then $\gamma$ satisfies
    \begin{align}
    \ddot{x}
    +
    \Gamma_{xx}^x\dot{x}^2
    +
    2\Gamma_{xy}^x\dot{x}\dot{y}
    +
    \Gamma_{yy}^x\dot{y}^2
    &=
    0,
    \label{eq:2d-geodesic-general}\\
    \ddot{y}
    +
    \Gamma_{xx}^y\dot{x}^2
    +
    2\Gamma_{xy}^y\dot{x}\dot{y}
    +
    \Gamma_{yy}^y\dot{y}^2
    &=
    0.
    \label{eq:2d-geodesic-general-2}
    \end{align}
    Substituting \eqref{eq:2d-christoffel-delta} and \eqref{eq:2d-christoffel-delta-2} into \eqref{eq:2d-geodesic-general}--\eqref{eq:2d-geodesic-general-2}, we obtain
    \begin{align}
    \ddot{x}
    -
    \frac{1}{\ed}
    \left[
    \partial_x \ed(\dot{x}^2-\dot{y}^2)
    +
    2\partial_y \ed\dot{x}\dot{y}
    \right]
    &=
    0,
    \label{eq:2d-qh-geodesic-x}\\
    \ddot{y}
    -
    \frac{1}{\ed}
    \left[
    \partial_y \ed(\dot{y}^2-\dot{x}^2)
    +
    2\partial_x \ed\dot{x}\dot{y}
    \right]
    &=
    0.
    \label{eq:2d-qh-geodesic-y}
    \end{align}
    These equations are valid on any open subset of \(\Omega\) on which \(\ed\)
is of the class \(C^{1,1}\).
    \end{nonsec}
    
    \section[Integrable Geodesic Equations in the Radially Symmetric Case]{Integrable Geodesic Equations in the Radially Symmetric Case}
\label{sec:radial-christoffel}

\begin{nonsec}{\bf Christoffel symbols in polar coordinates.}
In polar coordinates \((r,\theta)\) the Euclidean metric takes the form
\begin{equation}\label{eq:polar-euclidean}
\overline g=(dr)^2+r^2\,(d\theta)^2 .
\end{equation}
Its components are \(\overline g_{rr}=1\), \(\overline g_{\theta\theta}=r^2\) and
\(\overline g_{r\theta}=\overline g_{\theta r}=0\). The inverse has the
components \(\overline g^{rr}=1\), \(\overline g^{\theta\theta}=r^{-2}\) and
\(\overline g^{r\theta}=\overline g^{\theta r}=0\), see
\cite[Examples~13.12 and 13.31]{lee2013smooth}. Combining \eqref{eq:2d-metric}
with \eqref{eq:polar-euclidean} we obtain the polar coordinate expression of
the quasihyperbolic Riemannian metric
\begin{equation}\label{eq:polar-metric}
ds^2=\lambda^2\,\overline{g}=\lambda^2\bigl((dr)^2+r^2(d\theta)^2\bigr),
\qquad
\lambda=\frac{1}{\ed}.
\end{equation}
For a conformal metric of the form \eqref{eq:polar-metric} the Christoffel
symbols are
\begin{equation}\label{eq:polar-christoffel-r}
\Gamma_{rr}^r=\frac{\partial_r \lambda}{\lambda},
\qquad
\Gamma_{r\theta}^r=\frac{\partial_\theta \lambda}{\lambda},
\qquad
\Gamma_{\theta\theta}^r=-r-r^2\frac{\partial_r \lambda}{\lambda},
\end{equation}
and
\begin{equation}\label{eq:polar-christoffel-theta}
\Gamma_{rr}^\theta=-\frac{\partial_\theta \lambda}{\lambda r^2},
\qquad
\Gamma_{r\theta}^\theta=\frac{1}{r}+\frac{\partial_r \lambda}{\lambda},
\qquad
\Gamma_{\theta\theta}^\theta=\frac{\partial_\theta \lambda}{\lambda}.
\end{equation}
Using again \(\frac{\partial_r \lambda}{\lambda}=-\frac{\partial_r \ed}{\ed}\) and
\(\frac{\partial_\theta \lambda}{\lambda}=-\frac{\partial_\theta \ed}{\ed}\), we obtain
\begin{equation}\label{eq:polar-christoffel-delta-r}
\Gamma_{rr}^r=-\frac{\partial_r \ed}{\ed},
\qquad
\Gamma_{r\theta}^r=-\frac{\partial_\theta \ed}{\ed},
\qquad
\Gamma_{\theta\theta}^r=r^2\frac{\partial_r \ed}{\ed}-r,
\end{equation}
and
\begin{equation}\label{eq:polar-christoffel-delta-theta}
\Gamma_{rr}^\theta=\frac{\partial_\theta \ed}{\ed r^2},
\qquad
\Gamma_{r\theta}^\theta=\frac{1}{r}-\frac{\partial_r \ed}{\ed},
\qquad
\Gamma_{\theta\theta}^\theta=-\frac{\partial_\theta \ed}{\ed}.
\end{equation}
\end{nonsec}

\begin{nonsec}{\bf Geodesic equations in polar coordinates.}
A geodesic \(\gamma(t)=(r(t),\theta(t))\) satisfies
\begin{align}
\ddot{r}
+
\Gamma_{rr}^r\dot{r}^2
+
2\Gamma_{r\theta}^r\dot{r}\dot{\theta}
+
\Gamma_{\theta\theta}^r\dot{\theta}^2
&=
0,
\label{eq:polar-geodesic-r}\\
\ddot{\theta}
+
\Gamma_{rr}^\theta\dot{r}^2
+
2\Gamma_{r\theta}^\theta\dot{r}\dot{\theta}
+
\Gamma_{\theta\theta}^\theta\dot{\theta}^2
&=
0.
\label{eq:polar-geodesic-theta}
\end{align}
Substituting \eqref{eq:polar-christoffel-delta-r} and
\eqref{eq:polar-christoffel-delta-theta} to the above equations yields
\begin{align}
\ddot{r}
-
\frac{\partial_r \ed}{\ed}\dot{r}^2
-
2\frac{\partial_\theta \ed}{\ed}\dot{r}\dot{\theta}
+
\left(
r^2\frac{\partial_r \ed}{\ed}
-
r
\right)
\dot{\theta}^2
&=
0,
\label{eq:polar-qh-geodesic-r}\\
\ddot{\theta}
+
\frac{\partial_\theta \ed}{\ed r^2}\dot{r}^2
+
2\left(
\frac{1}{r}
-
\frac{\partial_r \ed}{\ed}
\right)
\dot{r}\dot{\theta}
-
\frac{\partial_\theta \ed}{\ed}
\dot{\theta}^2
&=
0.
\label{eq:polar-qh-geodesic-theta}
\end{align}
\end{nonsec}

\begin{nonsec}{\bf General formulation in the radially symmetric case.}
\label{subsec:radial-first-integral}
In a radially symmetric domain the quasihyperbolic metric has the form
\[ds^2=\frac{1}{\ed(r)^2}((dr)^2+r^2\,(d\theta)^2),
\]
where \(\ed(r)\)
depends only on \(r\), so that \(\partial_\theta\ed=0\). We assume that
\(\ed(r)\) is differentiable. This holds for the unit disk, for the
punctured plane and for the exterior of the unit disk. For an annulus the
function \(\ed(r)=\min\{r-a,b-r\}\) is not differentiable on the circle
\(r=(a+b)/2\), and the equations below hold only on each side of this circle.
Throughout this subsection, \(t\) is an affine parameter and a dot denotes \(d/dt\). 
From \eqref{eq:polar-qh-geodesic-r} and \eqref{eq:polar-qh-geodesic-theta} we
obtain the geodesic equations
\begin{align}
\ddot{r} - \frac{\ed'}{\ed}\,\dot{r}^2
+ \left(r^2\frac{\ed'}{\ed} - r\right)\dot{\theta}^2 &= 0,
\label{eq:geodesic_r} \\
\ddot{\theta} + 2\left(\frac{1}{r} - \frac{\ed'}{\ed}\right)
\dot{r}\dot{\theta} &= 0,
\label{eq:geodesic_theta}
\end{align}
Along a non-radial geodesic we write \(r'=dr/d\theta\). This is the derivative of \(r\) with respect to \(\theta\) along the geodesic, and it is not a partial derivative of a function of two variables. 
Equations \eqref{eq:geodesic_r} and
\eqref{eq:geodesic_theta} are the geodesic equations of the metric, and they
hold for every affine parameter \(t\). The relation between the length
functional, the energy functional and their common geodesics is discussed in
\cite[\S1.1.1,\S1.4]{santambrogio2023calculus}.
These equations admit a first integral, which we record in the following proposition.

\begin{prop}[Conserved quantity in the radially symmetric case]
\label{prop:radial-first-integral}
Let \(\Omega\) carry the radially symmetric quasihyperbolic metric
\(ds^2=\ed(r)^{-2}((dr)^2+r^2\,(d\theta)^2)\) with
\(\ed=\ed(r)>0\), and write \(\ed'=d\ed/dr\). Then the following
hold.

\begin{enumerate}
\item[\rm(i)] \emph{Non-radial geodesics.} If \(\dot\theta\) is not identically
zero, then it never vanishes and the geodesic can be parametrized as
\(r=r(\theta)\). Along it
\begin{equation}\label{eq:first-integral-r}
\frac{1}{\ed(r)}\sqrt{r^2+(r')^2}
-\frac{(r')^2}{\ed(r)\sqrt{r^2+(r')^2}} = C,
\end{equation}
equivalently,
\begin{equation}\label{eq:first-integral-r-simple}
\frac{r^2}{\ed(r)\sqrt{r^2+(r')^2}} = C,
\end{equation}
where \(C\) is a constant and \(r'=dr/d\theta\).

\item[\rm(ii)] \emph{Radial geodesics.} If \(\theta\) is constant, then
\begin{equation}\label{eq:first-integral-radial}
\frac{1}{\ed(r)}\,\dot{r} = \mathrm{constant}.
\end{equation}
In particular, if \(t\) is the arc length parameter, then
\(|\ed(r)^{-1}\dot{r}|=1\).
\end{enumerate}
\end{prop}

\begin{proof}
The Christoffel symbols computed above give the equations
\eqref{eq:geodesic_r} and \eqref{eq:geodesic_theta}. We treat the two cases
separately.

\medskip
\noindent\emph{(i) Non-radial geodesics.}
By \eqref{eq:geodesic_theta} we have
\[
\frac{d}{dt}\bigg(\frac{r^2\dot{\theta}}{\ed(r)^2}\bigg)
=\frac{r^2}{\ed(r)^2}\bigg(\ddot{\theta}+2\Big(\frac1r-\frac{\ed'}{\ed}\Big)\dot{r}\dot{\theta}\bigg)=0,
\]
so \(\omega=r^2\dot\theta/\ed(r)^2\) is constant. If \(\dot\theta(t_*)=0\) at some
point \(t_*\), then \(\omega=0\) and hence \(\dot\theta\equiv0\). Therefore either
\(\dot\theta\equiv0\), or \(\dot\theta\) never vanishes.

Suppose that \(\dot\theta\) never vanishes, and let \(t\) be the arc length
parameter. Then \(\dot{r}^2+r^2\dot\theta^2=\ed(r)^2\), and we can parametrize the
geodesic by \(\theta\), writing \(r=r(\theta)\) and \(r'=\dot{r}/\dot\theta\).
Since \(\sqrt{r^2+(r')^2}=\ed(r)/|\dot\theta|\), we obtain
\(
r^2/\bigl(\ed(r)\sqrt{r^2+(r')^2}\bigr)
=r^2|\dot\theta|/\ed(r)^2=|\omega|,
\)
which is constant. This proves \eqref{eq:first-integral-r-simple}, and
\eqref{eq:first-integral-r} follows because
\(r^2=(r^2+(r')^2)-(r')^2\). The same conserved quantity can also be
derived from the Beltrami identity
\(F-r'\,\partial F/\partial r'=C\) applied to
\(F(r,r')=\sqrt{r^2+(r')^2}/\ed(r)\).

\medskip
\noindent\emph{(ii) Radial geodesics.}
Suppose that \(\theta\) is constant, so that \(\dot\theta=0\). Then
\eqref{eq:geodesic_r} reduces to
\(\ddot{r}-\frac{\ed'}{\ed}\dot{r}^2=0\), and
\[
\frac{d}{dt}\Big(\frac{\dot{r}}{\ed(r)}\Big)
=\frac{\ddot{r}}{\ed(r)}-\frac{\ed'\,\dot{r}^2}{\ed(r)^2}=0,
\]
which gives \eqref{eq:first-integral-radial}. If \(t\) is the arc length
parameter, then \(ds^2=\frac{\dot{r}^2}{\ed(r)^2}(dt)^2=(dt)^2\), and therefore
\(|\dot{r}/\ed(r)|=1\).
\end{proof}
\end{nonsec}

We next compute the geodesics in the three basic radially symmetric domains
by using the conserved quantity.

\begin{example}[The unit disk]\label{ex:unit-disk}
Consider the quasihyperbolic metric on the unit disk
\(\mathbb{D}=\{z\in\mathbb{R}^2 : |z|<1\}\), where the boundary distance is
\(\ed(r)=1-r\). We seek geodesics of the form \(r=r(\theta)\). By
\eqref{eq:first-integral-r} with \(\ed(r)=1-r\) every non-radial geodesic
satisfies
\begin{equation}\label{eq:unit-disk-ode}
\frac{1}{1-r}\sqrt{r^2+(r')^2}
-\frac{(r')^2}{(1-r)\sqrt{r^2+(r')^2}} = C,
\end{equation}
where \(C\) is a constant and \(r'=dr/d\theta\). Combining the two terms
on the left gives
\(r^2/\bigl((1-r)\sqrt{r^2+(r')^2}\bigr)=C\), hence
\(\sqrt{r^2+(r')^2}=r^2/\bigl(C(1-r)\bigr)\). Squaring and solving for
\((r')^2\) gives
\((r')^2=\frac{r^2}{C^2(1-r)^2}\bigl(r^2-C^2(1-r)^2\bigr)\).
Separating variables leads to
\begin{equation}\label{eq:unit-disk-solution}
\theta - \theta_0
= \pm C\int_{r_0}^{r}
\frac{1-\varrho}{\varrho\sqrt{\varrho^2-C^2(1-\varrho)^2}} \, d\varrho.
\end{equation}
Set \(Q(\varrho)=\varrho^2-C^2(1-\varrho)^2\). The integrand equals
\(I_2'(\varrho)-I_1'(\varrho)\), where
\[
I_1(\varrho)=\int \frac{d\varrho}{\sqrt{Q(\varrho)}}\text{ and }
I_2(\varrho)=\int \frac{d\varrho}{\varrho\sqrt{Q(\varrho)}}.
\]
For \(0<C<1\) we have \(\beta=1-C^2>0\), and
\(I_1(\varrho)=\frac{1}{\sqrt{\beta}}\operatorname{arcosh}\frac{\beta\varrho+C^2}{C}\).
For \(C=1\) we have \(I_1(\varrho)=\sqrt{2\varrho-1}\). For \(C>1\) we have
\(I_1(\varrho)=\frac{1}{\sqrt{C^2-1}}\arcsin\frac{(C^2-1)\varrho-C^2}{C}\).
The second integral is
\(I_2(\varrho)=\frac1C\arcsin\frac{C(\varrho-1)}{\varrho}\) for every \(C>0\).
Consequently
\(\theta-\theta_0=\pm C\,\bigl(I_2(r)-I_1(r)\bigr)\big|_{r_0}^{r}\).
The radicand \(Q\) vanishes at \(r=C/(1+C)\), which is the minimal value of
\(r\) along the geodesic, where \(r'\) changes sign. Moreover, the geodesic is the
union of the two branches given by the integral with a fixed sign, which are
symmetric with respect to the ray through the turning point.
\end{example}

\begin{example}[The punctured plane]\label{ex:punctured-plane}
Consider the punctured plane \(\Omega=\mathbb{R}^2\setminus\{0\}\), where the
boundary distance is \(\ed(r)=r\). By \eqref{eq:first-integral-r}
with \(\ed(r)=r\) every non-radial geodesic \(r=r(\theta)\) satisfies
\begin{equation}\label{eq:punctured-plane-ode}
\frac{1}{r}\sqrt{r^2+(r')^2}
-\frac{(r')^2}{r\sqrt{r^2+(r')^2}} = C.
\end{equation}
Combining the two terms gives \(r/\sqrt{r^2+(r')^2}=C\), and the left side
lies in \((0,1]\). Hence \(0<C\le1\) for every non-radial geodesic, and the
value \(C>1\) cannot occur. Squaring and solving for \((r')^2\) gives
\((r')^2=r^2(1/C^2-1)\). Set \(\kappa=\sqrt{1/C^2-1}\). Then
\(dr/d\theta=\pm\kappa r\), and separation of variables gives the logarithmic
spiral
\begin{equation}\label{eq:punctured-plane-solution}
r(\theta)=r_0 e^{\pm\kappa(\theta-\theta_0)}.
\end{equation}
If \(C=1\), then \(\kappa=0\) and the geodesics are the circles
\(r=\mathrm{constant}\). The radial geodesics are the rays
\(\theta=\mathrm{constant}\), where \(r(t)=r_0e^{\pm t}\) in the arc length
parameter \(t\).
\end{example}

\begin{example}[The exterior of the unit disk]\label{ex:exterior-disk}
Consider the exterior of the unit disk \(\Omega=\mathbb{R}^2\setminus\overline{\mathbb{D}}\),
where the boundary distance is \(\ed(r)=r-1\). By
\eqref{eq:first-integral-r} with \(\ed(r)=r-1\) every non-radial geodesic
\(r=r(\theta)\), \(r>1\), satisfies
\begin{equation}\label{eq:exterior-disk-ode}
\frac{1}{r-1}\sqrt{r^2+(r')^2}
-\frac{(r')^2}{(r-1)\sqrt{r^2+(r')^2}} = C.
\end{equation}
Combining the two terms gives
\(r^2/\bigl((r-1)\sqrt{r^2+(r')^2}\bigr)=C\), hence
\(\sqrt{r^2+(r')^2}=r^2/\bigl(C(r-1)\bigr)\). Squaring and solving for
\((r')^2\) leads to
\((r')^2=\frac{r^2}{C^2(r-1)^2}Q(r)\), where
\(Q(r)=r^2-C^2(r-1)^2\). The radicand is nonnegative exactly when \(r\ge C(r-1)\). This holds for
every \(r>1\) when \(C\le1\), and it means \(1<r\le C/(C-1)\) when \(C>1\). Separating variables gives
\[
\theta-\theta_0=\pm C\int_{r_0}^{r}\frac{\varrho-1}{\varrho\sqrt{Q(\varrho)}}\,d\varrho.
\]
The integrand equals \(I_1'(\varrho)-I_2'(\varrho)\), where \(I_1\) and \(I_2\) are
the functions defined in Example~\ref{ex:unit-disk}. Hence
\(\theta-\theta_0=\pm C\,\bigl(I_1(r)-I_2(r)\bigr)\big|_{r_0}^{r}\).
\end{example}

    \begin{rem}
        The radially symmetric case can also be
investigated using the method from \cite[p. 31]{Gelfand1963}.
    \end{rem}

    \section{Angle domains and strip domains}
    \begin{nonsec}{\bf Medial axis and non-differentiability.}
We conjecture that the variation of the trajectories of quasihyperbolic
geodesics is tied to the medial axis in a convex domain. In
\cite{gao2026shortest} the phenomena of bifurcation of geodesics and the
behavior of geodesics in rectangular domains are studied, while in
\cite{Linden} the behavior of geodesics in a convex angle domain is
described in terms of the bisector. The geodesic equations depend on
\(\delta\), hence they change across the medial axis. For instance, in a
strip domain the quasihyperbolic geodesic equations in the upper half and in
the lower half are not the same.

Before pursuing this discussion, we record the link between the medial axis
and the non-differentiable set of \(\delta\). We follow M\'erigot
\cite{merigot2009detection}. For a compact set \(K\subset\mathbb{R}^n\), let
\[
d_K(z)=\min_{w\in K}|z-w|.
\]
M\'erigot \cite[Chapter~I]{merigot2009detection} shows that for
\(z\notin K\) the set of points with at least two closest points in \(K\)
equals the set of points where \(d_K\) is not differentiable, so that
\begin{align}\label{eq:med-axis-compact}
\begin{split}
\mathrm{Med}(K)
&=
\{z\in\mathbb{R}^n\setminus K:\ d_K \text{ is not differentiable at } z\} \\
&=
\{z\in\mathbb{R}^n\setminus K:\ \#\operatorname{proj}_K(z)\ge 2\}.
\end{split}
\end{align}
We take \eqref{eq:med-axis-compact} as the definition of the medial axis of
a compact set. For a domain \(\Omega\subsetneq\mathbb{R}^n\) we set
\(\mathrm{Med}(\Omega)=\{z\in\Omega:\ \#\operatorname{proj}_{\partial\Omega}(z)\ge 2\}\).

The angle domain \(\Omega_\alpha\) and the strip domain \(S_h\) are not
compact, so \eqref{eq:med-axis-compact} does not apply to them directly.
Nevertheless, in both examples the argument only needs a compact
localization. For every point \(z_0\) in the domain and every \(R>0\) such
that \(\overline B(z_0,R)\) lies inside the domain, choose
\(R'>\delta(z_0)+2R\) and set
\(K=\overline B(z_0,R')\cap\partial\Omega\). Then \(K\) is compact, and for
\(z\in\overline B(z_0,R)\) every closest boundary point \(w\) of \(z\)
satisfies
\[
|w-z_0|\le|w-z|+|z-z_0|\le\delta(z)+R\le\delta(z_0)+2R<R',
\]
so \(w\in K\), and the restriction of \(\delta\) to \(\overline B(z_0,R)\)
is the distance to \(K\). Applying \eqref{eq:med-axis-compact} to this
\(K\) and letting \(z_0\) and \(R\) vary, we obtain, for every interior
point \(z\) of the domain,
\[
z\in\mathrm{Med}(\Omega)
\iff
\delta \text{ is not differentiable at } z
\iff
\#\operatorname{proj}_{\partial\Omega}(z)\ge 2.
\]
Thus the identification of the medial axis with the non-differentiable set
of \(\delta\) remains valid in the non-compact angle and strip domains, and
the medial axis is precisely the set on which the geodesic equations have to
be discussed separately from the smooth part.
\end{nonsec}

    In this section we discuss the behavior of geodesics in the angle domain and
in the strip domain. For the angle domain
\[
\Omega_\alpha = \left\{ (r,\theta) \in \mathbb{R}^2 : 0 < r < \infty,\; 0 < \theta < \alpha \right\},
\]
where \(\alpha \in (0,\pi)\), the boundary distance function is explicitly
\[
\delta(r,\theta) = r \cdot \min\{\sin\theta,\sin( \alpha-\theta)\}.
\]
This function is smooth except on the bisector \(\theta = \alpha/2\), where
it is not differentiable. Hence
\[
\Med(\Omega_\alpha) = \left\{ (r,\alpha/2) : r > 0 \right\},
\]
which is precisely the bisector $\bisec$.

\begin{nonsec}{\bf Convex case.}
When \(\alpha \in (0,\pi)\), the angle domain \(\Omega_\alpha\) is a convex
domain in \(\mathbb{R}^2\). In a proper subdomain of the plane the
quasihyperbolic metric is complete, see \cite{hariri2020conformally}, so
quasihyperbolic geodesics exist between any two points. Since
\(\mathbb{R}^2\) is uniformly convex, the uniqueness theorem of
\cite[Theorem~2.11]{MartioVaisala2011} applies, and the
quasihyperbolic geodesic is unique.

Our aim is to relate the angle domain and the strip domain, so we first
recall \cite[Theorem~4.6]{Linden}.

    \begin{thm}[\cite{Linden}, Theorem 4.6]\label{thm:linden-angle-cases}
    Let \(\alpha \in (0, \pi)\), and let \(x, y \in \Omega_\alpha\) be such that \(|y| \le |x|\).
    Let \(\bisec\) denote the bisector, and let \(E = \Omega_{\alpha/2}\) and \(F = \Omega_\alpha \setminus \overline{\Omega_{\alpha/2}}\) be the lower and upper components of \(\Omega_\alpha \setminus \bisec\), respectively.
    For \(z \in \Omega_\alpha\), let \(\mathcal{C}_s(z)\) and \(\mathcal{C}_l(z)\) denote the unique small and large tangent circles through \(z\), respectively, which are orthogonal to the corresponding boundary line of \(\Omega_\alpha\) and tangent to \(\bisec\).
    Let \(z_1 = \mathcal{C}_l(y) \cap \bisec\) and \(z_2 = \mathcal{C}_s(x) \cap \bisec\) be the corresponding tangency points.
    Denote by \(\rho_E\) (resp.\ \(\rho_F\)) the hyperbolic metric of the half-plane containing \(E\) (resp.\ \(F\)).
    Then the quasihyperbolic geodesic \(J_{k_{\Omega_\alpha}}[x,y]\) is given by one of the following curves:

\begin{enumerate}[(i)]
        \item % \textbf{Case 1:}
        \(x, y \in \bisec\). Then \(J_{k_{\Omega_\alpha}}[x,y] = [x,y]\).
        \item %\textbf{Case 2:}
        \(|x| = |y|\). Then \(J_{k_{\Omega_\alpha}}[x,y]\) is a circular arc on the circle \(S^1(0,|x|)\).
        \item %\textbf{Case 3:}
        \(x, y \in E\) and \(|z_1| \ge |z_2|\). Then \(J_{k_{\Omega_\alpha}}[x,y] = J_{\rho_E}[x,y]\).
        \item %\textbf{Case 4:}
        \(x \in E\), \(y \in E \cup F\) and \(|z_1| \le |z_2|\). Then
        \(
            J_{k_{\Omega_\alpha}}[x,y] = J_{\rho_E}[x,z_2] \cup [z_2,z_1] \cup J_{\rho_y}[y,z_1]
        \),
        where \(\rho_y := \rho_E\) if \(y \in E\) and \(\rho_y := \rho_F\) if \(y \in F\).
        \item %\textbf{Case 5:}
        \(x \in E\), \(y \in F\) and \(|z_1| \ge |z_2|\). Then
        \(
            J_{k_{\Omega_\alpha}}[x,y] = J_{\rho_E}[x,z] \cup J_{\rho_F}[z,y]
        \),
        where \(z \in [z_1, z_2] \subset \bisec\) is the unique point  \(z\) where the concatenated curve is differentiable.

\end{enumerate}
The case \(x\in F\) follows by reflection in \(\bisec\). Cases (iii), (iv) and
(v) overlap at \(|z_1|=|z_2|\), where the segment degenerates to a single
point and the two descriptions agree. The cases where \(x\) or \(y\) lies on
\(\bisec\) follow from the adjacent cases by a limiting argument.
    \end{thm}

The five cases of Theorem~\ref{thm:linden-angle-cases} are illustrated in
Figure~\ref{fig:angle-cases}.

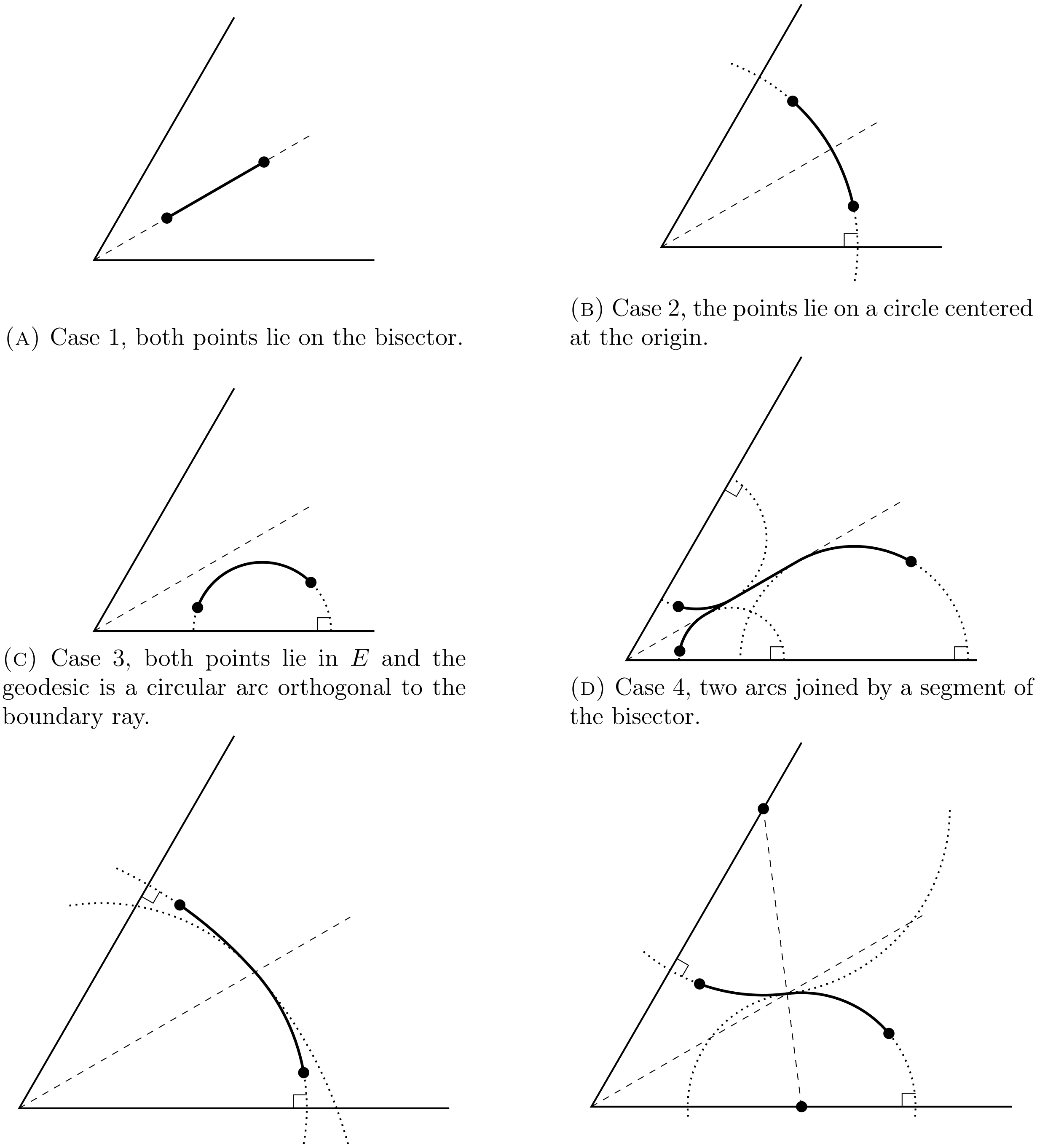
\begin{figure}[htbp]
    		\begin{subfigure}[b]{0.45\linewidth}
			\centering
	\begin{tikzpicture}[scale=0.4, baseline={(0,-0.8)}]
		%--BASIC SHAPE---------------------
		%------DEFINITIONS-----------------
		\def\fii{60}; 
		\def\sidelength{11}; % length of the displayed domain sides
		\coordinate (o) at (0:0); % origin
		\coordinate (s0) at (0:\sidelength); % right side endpoint
		\coordinate (s1) at (\fii:\sidelength); % left side endpoint
		\coordinate (bis) at (\fii/2:\sidelength-1); % medial axis endpoint
		\coordinate (z1) at (\fii/2:0.3*\sidelength); % point on medial axis closest to origin
		\coordinate (z2) at (\fii/2:0.7*\sidelength); % point on medial axis furthest to origin
		%-------LINES-----------------------
		\draw[thick] (s0) -- (o) -- (s1); % boundary
		\draw[dashed] (o) -- (bis); % medial axis
		\draw[very thick] (z1) -- (z2); % geodesic between z1 and z2
		%-------NODES-----------------------
		\draw \foreach \x in {(z1),(z2)} {
			\x node[circle, fill=black, inner sep=0pt, minimum width=5pt] {} }; % black nodes 
		%--END OF BASIC SHAPE---------------
	    \end{tikzpicture}
			\caption{Case 1, both points lie on the bisector.}
		\end{subfigure}
		\hfill
		\begin{subfigure}[b]{0.45\linewidth}
			\centering
	\begin{tikzpicture}[scale=0.4]
		%--BASIC SHAPE---------------------
		%------DEFINITIONS-----------------
		\def\fii{60}; 
		\def\sidelength{11}; % length of the displayed domain sides
		\def\dist{0.7}; % distance coefficient of the points and circle from the origin
		\def\cza{0.2}; % multiplier for z1 degree
		\def\czb{0.8}; % multiplier for z2 degree
		\coordinate (o) at (0:0); % origin
		\coordinate (s0) at (0:\sidelength); % right side endpoint
		\coordinate (s1) at (\fii:\sidelength); % left side endpoint
		\coordinate (bis) at (\fii/2:\sidelength-1); % medial axis endpoint
		\coordinate (z1) at (\cza*\fii:\dist*\sidelength); % bottom point
		\coordinate (z2) at (\czb*\fii:\dist*\sidelength); % top point
		%-------LINES-----------------------
		\draw[thick] (s0) -- (o) -- (s1); % boundary
		\draw[dashed] (o) -- (bis); % medial axis
		\draw[very thick] (z1) arc (\cza*\fii:\czb*\fii:\dist*\sidelength); % geodesic between z1 and z2
		\draw[thick, dotted] (-10:\dist*\sidelength) arc (-10:\fii+10:\dist*\sidelength); % circular arc
		%-------NODES-----------------------
		\draw \foreach \x in {(z1),(z2)} {
			\x node[circle, fill=black, inner sep=0pt, minimum width=5pt] {} }; % black nodes 
		%--END OF BASIC SHAPE---------------
		%-----------------------------------
		%--ANGLES---------------------------
		\coordinate (t) at (0:\dist*\sidelength); % where the circle touches the bottom boundary
		\coordinate (ty) at ($(t)+(90:1)$); % for drawing the right angle at t
		\draw pic [draw, angle radius = 6 pt] {right angle=o--t--ty}; % right angle of the circle touching the bottom boundary
	\end{tikzpicture}
			\caption{Case 2, the points lie on a circle centered at the origin.}
		\end{subfigure}
		\begin{subfigure}[b]{0.45\linewidth}
				\centering
			\begin{tikzpicture}[scale=0.4]
				%--BASIC SHAPE---------------------
		%------DEFINITIONS-----------------
		\def\fii{60}; 
		\def\sidelength{11}; % length of the displayed domain sides
		\def\dist{0.7}; % distance coefficient of the points and circle from the origin
		\def\cza{45}; % z1 degree relative to the centre c
		\def\czb{160}; % z2 degree relative to the centre c
		\def\radius{2.7}; % radius of the circle
		\coordinate (o) at (0:0); % origin
		\coordinate (s0) at (0:\sidelength); % right side endpoint
		\coordinate (s1) at (\fii:\sidelength); % left side endpoint
		\coordinate (bis) at (\fii/2:\sidelength-1); % medial axis endpoint
		\coordinate (c) at (0:0.6*\sidelength); % circle centre
		\coordinate (t) at ($(c)+(0:\radius)$); % where the circle touches the bottom boundary on the right
		\coordinate (z1) at ($(c)+(\cza:\radius)$); % right point
		\coordinate (z2) at ($(c)+(\czb:\radius)$); % left point
		%-------LINES-----------------------
		\draw[thick] (s0) -- (o) -- (s1); % boundary
		\draw[dashed] (o) -- (bis); % medial axis
		\draw[very thick] (z1) arc (\cza:\czb:\radius); % geodesic between z1 and z2
		\draw[thick, dotted] (t) arc (0:180:\radius); % circular arc
		%-------NODES-----------------------
		\draw \foreach \x in {(z1),(z2)} {
			\x node[circle, fill=black, inner sep=0pt, minimum width=5pt] {} }; % black nodes 
		%--END OF BASIC SHAPE---------------
		%-----------------------------------
		%--ANGLES---------------------------
		\coordinate (ty) at ($(t)+(90:1)$); % for drawing the right angle at t
		\draw pic [draw, angle radius = 6 pt] {right angle=c--t--ty}; % right angle of the circle touching the bottom boundary
			\end{tikzpicture}
			\caption{Case 3, both points lie in \(E\) and the geodesic is a circular arc orthogonal to the boundary ray.}
		\end{subfigure}
        \hfill
        \begin{subfigure}[b]{0.45\linewidth}
				\centering
			\begin{tikzpicture}[scale=0.5]
				%--BASIC SHAPE---------------------
		%------DEFINITIONS-----------------
		\def\fii{60}; 
		\def\sidelength{11}; % length of the displayed domain sides
		\coordinate (o) at (0:0); % origin
		\coordinate (s0) at (0:\sidelength); % right side endpoint
		\coordinate (s1) at (\fii:\sidelength); % left side endpoint
		\coordinate (bis) at (\fii/2:\sidelength-1); % medial axis endpoint
		\def\da{0.4}; % distance coefficient for circle 1 centre from the origin
		\coordinate (c1) at (\fii:\da*\sidelength); % circle 1 centre on top boundary
		\def\ra{{\da*\sidelength*sin(\fii/2)}}; % radius of circle 1
		\coordinate (c1t) at ($(c1)+(\fii:\ra)$); % where circle 1 touches the top boundary on the right
		\coordinate (m1) at ($(c1)+(270+\fii/2:\ra)$); % where circle 1 touches the medial axis
		\def\db{0.3}; % distance coefficient for circle 2 centre from the origin
		\coordinate (c2) at (0:\db*\sidelength); % circle 2 centre on bottom boundary (left)
		\def\rb{{\db*\sidelength*sin(\fii/2)}}; % radius of circle 2
		\coordinate (c2t) at ($(c2)+(0:\rb)$); % where circle 2 touches the bottom boundary on the right
		\coordinate (m2) at ($(c2)+(90+\fii/2:\rb)$); % where circle 2 touches the medial axis
		\def\dc{0.65}; % distance coefficient for circle 3 centre from the origin
		\coordinate (c3) at (0:\dc*\sidelength); % circle 3 centre on bottom boundary (right)
		\def\rc{{\dc*\sidelength*sin(\fii/2)}}; % radius of circle 3
		\coordinate (c3t) at ($(c3)+(0:\rc)$); % where circle 3 touches the bottom boundary on the right
		\coordinate (m3) at ($(c3)+(90+\fii/2:\rc)$); % where circle 2 touches the medial axis
		\coordinate (z1) at ($(c1)+(255:\ra)$); % point z1 on circle 1
		\coordinate (z2) at ($(c2)+(170:\rb)$); % point z2 on circle 2
		\coordinate (z3) at ($(c3)+(60:\rc)$); % point z3 on circle 3
		%-------LINES-----------------------
		\draw[thick] (s0) -- (o) -- (s1); % boundary
		\draw[dashed] (o) -- (bis); % medial axis
		\draw[thick, dotted] ($(c1)-(\fii:\ra)$) arc (180+\fii:360+\fii:\ra); % circle 1
		\draw[thick, dotted] (c2t) arc (0:180:\rb); % circle 2
		\draw[thick, dotted] (c3t) arc (0:180:\rc); % circle 3
		\draw[very thick] (m1) arc (270+\fii/2:255:\ra); % geodesic from m1 to z1
		\draw[very thick] (m2) arc (90+\fii/2:170:\rb); % geodesic from m2 to z2
		\draw[very thick] (z3) arc (60:90+\fii/2:\rc); % geodesic from z3 to m3
		\draw[very thick] (m2) -- (m3); % geodesic from m2 to m3
		%-------NODES-----------------------
		\draw \foreach \x in {(z1),(z2),(z3)} {
			\x node[circle, fill=black, inner sep=0pt, minimum width=5pt] {} }; % black nodes 
		%--END OF BASIC SHAPE---------------
		%-----------------------------------
		%--ANGLES---------------------------
		\coordinate (c1ty) at ($(c1t)+(\fii-90:1)$); % for drawing the right angle at c1t
		\draw pic [draw, angle radius = 6 pt] {right angle=c1--c1t--c1ty}; % right angle of circle 1
		\coordinate (c2ty) at ($(c2t)+(90:1)$); % for drawing the right angle at c2t
		\draw pic [draw, angle radius = 6 pt] {right angle=c2--c2t--c2ty}; % right angle of circle 2
		\coordinate (c3ty) at ($(c3t)+(90:1)$); % for drawing the right angle at c3t
		\draw pic [draw, angle radius = 6 pt] {right angle=c3--c3t--c3ty}; % right angle of circle 3
			\end{tikzpicture}
			\caption{Case 4, two arcs joined by a segment of the bisector.}
		\end{subfigure}
        \begin{subfigure}[b]{0.45\linewidth}
        \centering
		\begin{tikzpicture}[scale=0.75]
        %--BASIC SHAPE---------------------
		%------DEFINITIONS-----------------
		\def\fii{60}; 
		\def\sidelength{9}; % length of the displayed domain sides
		\coordinate (o) at (0:0); % origin
		\coordinate (s0) at (0:\sidelength); % right side endpoint
		\coordinate (s1) at (\fii:\sidelength); % left side endpoint
		\coordinate (bis) at (\fii/2:\sidelength-1); % medial axis endpoint
		\def\RR{9}; % large circle radius
		\def\rr{4.2941}; % small circle radius
		\coordinate (C) at (180+\fii:0.4*\RR); % large circle centre
		\coordinate (c) at (0:1.725); % small circle centre
		\def\alf{20.2651}; % degree from (c) to where the large circle hits the x-axis
		\def\bet{41.5370}; % degree from (c) to where the large circle hits the medial axis
		\coordinate (z1) at ($(C)+(55:\RR)$); % point z1 on the larger circle
		\coordinate (z2) at ($(c)+(10:\rr)$); % point z2 on the smaller circle
		%-------LINES-----------------------
		\draw[thick] (s0) -- (o) -- (s1); % boundary
		\draw[dashed] (o) -- (bis); % medial axis
		\draw[thick, dotted] ($(C)+(\alf-5:\RR)$) arc (\alf-5:\fii+5:\RR); % large circle
		\draw[thick, dotted] ($(c)+(-10:\rr)$) arc (-10:100:\rr); % small circle
		\draw[very thick] ($(C)+(\bet:\RR)$) arc (\bet:55:\RR); % geodesic segment from medial axis to z1
		\draw[very thick] (z2) arc (10:42:\rr); % geodesic segment from medial axis to z2
		%-------NODES-----------------------
		\draw \foreach \x in {(z1),(z2)} {
			\x node[circle, fill=black, inner sep=0pt, minimum width=5pt] {} }; % black nodes 
		%--END OF BASIC SHAPE---------------
		%-----------------------------------
		%--ANGLES---------------------------
		\coordinate (Ct) at ($(C)+(\fii:\RR)$); % where the large circle hits the top boundary
		\coordinate (Cty) at ($(Ct)+(\fii-90:1)$); % for drawing the right angle at Ct
		\draw pic [draw, angle radius = 6 pt] {right angle=C--Ct--Cty}; % right angle of the large circle
		\coordinate (ct) at ($(c)+(0:\rr)$); % where the small circle hits the bottom boundary
		\coordinate (cty) at ($(ct)+(90:1)$); % for drawing the right angle at ct
		\draw pic [draw, angle radius = 6 pt] {right angle=c--ct--cty}; % right angle of the large circle
	\end{tikzpicture}
            \caption{Case 5, two arcs tangent to each other at a single point of the bisector. Type 1.}
        \end{subfigure}
        \hfill
        \begin{subfigure}[b]{0.45\linewidth}
        \centering
		\begin{tikzpicture}[scale=0.6, baseline={(0,-0.6)}]
        %--BASIC SHAPE---------------------
		%------DEFINITIONS-----------------
		\def\fii{60}; 
		\def\sidelength{11}; % length of the displayed domain sides
		\coordinate (o) at (0:0); % origin
		\coordinate (s0) at (0:\sidelength); % right side endpoint
		\coordinate (s1) at (\fii:\sidelength); % left side endpoint
		\coordinate (bis) at (\fii/2:\sidelength-1); % medial axis endpoint
		\coordinate (c1) at (0:5.5); % circle centre on bottom boundary
		\def\ra{2.9807}; % radius of circle 1
		\coordinate (c2) at (\fii:9); % circle centre on top boundary
		\def\rb{4.8774}; % radius of circle 2
		\coordinate (m) at (\fii*0.5:5.9129); % where line between circle centres hits the medial axis
		\coordinate (z1) at ($(c1)+(40:\ra)$); % point z1 on circle 1
		\coordinate (z2) at ($(c2)+(250:\rb)$); % point z2 on circle 2
		%-------LINES-----------------------
		\draw[thick] (s0) -- (o) -- (s1); % boundary
		\draw[dashed] (o) -- (bis); % medial axis
		\draw[dashed] (c1) -- (c2); % line between the circle centres
		\draw[thick, dotted] ($(c1)+(-5:\ra)$) arc (-5:185:\ra); % circle 1
		\draw[thick, dotted] ($(c2)+(230:\rb)$) arc (230:360:\rb); % circle 2
		\draw[very thick] ($(z1)$) arc (40:97.3109:\ra); % geodesic segment from z1 to the medial axis
		\draw[very thick] ($(z2)$) arc (250:277.311:\rb); % geodesic segment from z2 to the medial axis
		%-------NODES-----------------------
		\draw \foreach \x in {(c1),(c2),(z1),(z2)} {
			\x node[circle, fill=black, inner sep=0pt, minimum width=5pt] {} }; % black nodes 
		%--END OF BASIC SHAPE---------------
		%-----------------------------------
		%--ANGLES---------------------------
		\coordinate (c1t) at ($(c1)+(0:\ra)$); % where circle 1 hits the bottom boundary
		\coordinate (c1ty) at ($(c1t)+(90:1)$); % for drawing the right angle at c1
		\draw pic [draw, angle radius = 6 pt] {right angle=c1--c1t--c1ty}; % right angle of the large circle
		\coordinate (c2t) at ($(c2)+(\fii+180:\rb)$); % where circle 2 hits the top boundary
		\coordinate (c2ty) at ($(c2t)+(\fii+270:1)$); % for drawing the right angle at c2t
		\draw pic [draw, angle radius = 6 pt] {right angle=c2--c2t--c2ty}; % right angle of the large circle
	\end{tikzpicture}
            \caption{Case 5, two arcs tangent to each other at a single point of the bisector. Type 2.}
        \end{subfigure}
        \caption{The five cases of Lind\'en's classification of quasihyperbolic
geodesics in the angle domain \(\Omega_\alpha\) of
Theorem~\ref{thm:linden-angle-cases}.}
\label{fig:angle-cases}
    	\end{figure}

    \end{nonsec}

    \begin{nonsec}{\bf Behavior of geodesics in the strip domain.}\label{nsec:stripbehavior}

    Our hypothesis is that the behavior of geodesics in a strip domain should be similar to that in an angle domain. This was supported by our computer tests using the method in \cite{gao2026shortest}. We follow the proof idea from \cite[Lemma~4.1]{Linden} to \cite[Theorem~4.6]{Linden}.

Let \(h \in (0,\infty)\) and let \(S_h = \{ z \in \C : |\Im z| < h\}\) be the strip domain. Throughout this subsection, points are written as complex numbers $z=x+iy$. The medial axis of $S_h$ is the real line
\(\mathcal{M}=\{z \in S_h : \Im z = 0\}\), and we write \(F_1 = \{ z \in S_h : \Im z < 0\}\) and \(F_2 = \{ z \in S_h : \Im z > 0\}\) for the lower and upper components of \(S_h \setminus \mathcal{M}\).

Recall that in the angle domain, the two tangent circles are naturally distinguished as the ''small'' and ''large'' circles due to the apex. In the strip domain, however, the boundary lines $\Im z=\pm h$ are parallel, so the two tangent circles always have the same radius $h$. Therefore, we distinguish them by their relative position with respect to the medial axis~$\mathcal{M}$: we denote by \(\mathcal{C}_L(z)\) the \emph{left tangent circle} and by \(\mathcal{C}_R(z)\) the \emph{right tangent circle} of a point $z \in S_h \setminus \mathcal{M}$. We call
\[ w_z^L = \mathcal{C}_L \cap \mathcal{M}, \qquad w_z^R = \mathcal{C}_R \cap \mathcal{M} \]
the left and right \emph{tangency points} of $z$. For $z\in \mathcal{M}$, we set $w_z^L = w_z^R = z$. With
\[ \tau_z = \sqrt{h^2 - (h- \Im z)^2} \]
we have $\Re w_z^L = \Re z - \tau_z$ and $\Re w_z^R = \Re z + \tau_z$.
    
We then state the following useful geometric observation.

    \begin{lem}\label{lem:tangent-point}
        Let $p \in F_1$. There exist unique circles $\mathcal{C}_L(p)$ and $\mathcal{C}_R(p)$ of radius $h$ such that $p \in \mathcal{C}_L(p) \cap \mathcal{C}_R(p)$, both circles are orthogonal to the line $\Im z = -h$ and both are tangent to $\mathcal{M}$. Their centers are $p_L - ih$ and $p_R - ih$ where

        \begin{align}
            p_L = \Re p-\sqrt{h^2-(h+\Im p)^2}=\Re p - \sqrt{-\Im p \,(\Im p+2h)}, \\
            p_R = \Re p+\sqrt{h^2-(h+\Im p)^2}=\Re p + \sqrt{-\Im p \,(\Im p+2h)}.
        \end{align}

        The circles $\mathcal{C}_L(p)$ and $\mathcal{C}_R(p)$ are called the left and the right tangent circle of $p$, respectively, thus $w_p^L=p_L$ and $w_p^R=p_R$. The symmetric statement holds for points in $F_2$.
    \end{lem}

    \begin{lem}\label{lem:geodesic-on-medial-axis-strip}
% Let \(S_h\subset\mathbb{C}\), \(h\in(0,\infty)\), be the strip domain
% \(S_h=\{z=x+iy : -h<y<h\}\), and let
% \(\mathcal{M}=\{(x,0)\mid x\in\mathbb{R}\}\) be its medial axis. Let
% \(A=(x_1,0)\) and \(B=(x_2,0)\) be points of \(\mathcal{M}\). 
Let $A,B \in \mathcal{M}$. The
quasihyperbolic geodesic joining \(A\) and \(B\) is the Euclidean line
segment \(J_{k_{S_h}}[A,B]=[A,B]\subset\mathcal{M}\).
\end{lem}

\begin{proof}
We prove the statement for \(h=1\). The general case \(h>0\)
follows by scaling.

On \(\mathcal{M}\) we have \(\delta(z)=1-|\Im z|=1\), hence the quasihyperbolic density
satisfies \(\lambda(z)=1/\delta(z)=1\). Therefore the quasihyperbolic length
of the Euclidean segment \([A,B]\) equals
\begin{equation}\label{eq:upper-bound-strip}
\ell_{k_{S_h}}([A,B])
=
\int_{[A,B]}\lambda(z)\,|dz|
=
\int_{[A,B]}1\,|dz|
=
|A-B|.
\end{equation}
Let \(\gamma:[0,1]\to S_h\) be any rectifiable curve joining \(A\) and
\(B\). Since \(\delta(z)=1-|\Im z|\le 1\), we have \(1/\delta(z)\ge 1\).
Consequently,
\begin{equation}\label{eq:lower-bound-strip}
\ell_{k_{S_h}}(\gamma)
=
\int_\gamma\frac{|dz|}{\delta(z)}
\ge
\int_\gamma|dz|
=
\ell_{\mathrm{Euc}}(\gamma)
\ge
|A-B|.
\end{equation}
Combining \eqref{eq:upper-bound-strip} and \eqref{eq:lower-bound-strip}, we
obtain \(\ell_{k_{S_h}}([A,B])=|A-B|\le\ell_{k_{S_h}}(\gamma)\) for
every rectifiable curve \(\gamma\) joining \(A\) and \(B\). Hence the
segment \([A,B]\) minimizes the quasihyperbolic length among all such
curves.

It remains to identify the equality case. Equality in
\eqref{eq:lower-bound-strip} requires \(\delta(z)=1-|\Im z|=1\) for almost
every \(z\in\gamma\), which forces \(\Im z=0\), that is \(\gamma\subset\mathcal{M}\).
Equality in \(\ell_{\mathrm{Euc}}(\gamma)\ge|A-B|\) then forces \(\gamma\) to
coincide with the Euclidean segment \([A,B]\). Therefore the minimizer is
unique and equals \([A,B]\).
\end{proof}

We follow the method of Lind\'en. On \(F_1\) we have
\(\delta(z)=h+\Im z\), so the quasihyperbolic density coincides there with
the density \(1/(h+\Im z)\) of the hyperbolic metric \(\rho_{F_1}\) of the
half-plane \(\{\Im z>-h\}\), normalized to constant curvature \(-1\). By
Lemma~\ref{lem:geodesic-on-medial-axis-strip} the segment of \(\mathcal{M}\) is
the shortest connection between any two of its points. These two facts
together with the tangent circles of Lemma~\ref{lem:tangent-point}
determine the geodesic.

\begin{lem}\label{lem:same-side-touch-strip}
Let \(p,q\in \overline{F_1}\) with \(\Re p\le\Re q\).
The quasihyperbolic geodesic \(J_{k_{S_h}}[p,q]\) touches
\(\mathcal{M}\) if and only if \(\Re w_p^R\le\Re w_q^L\), and in that case
\[J_{k_{S_h}}[p,q]=J_{\rho_{F_1}}[p,w_p^R]\cup[w_p^R,w_q^L]\cup J_{\rho_{F_1}}[w_q^L,q].\]
If \(\Re w_p^R>\Re w_q^L\), then \(J_{k_{S_h}}[p,q]=J_{\rho_{F_1}}[p,q]\), and this
hyperbolic arc avoids \(\mathcal{M}\).
\end{lem}

\begin{proof}
The strip \(S_h\) is convex, so by the argument of the convex case above the
quasihyperbolic geodesic \(J_{k_{S_h}}[p,q]\) exists and is unique, and it
realizes the distance between \(p\) and \(q\). We denote this geodesic by \(\gamma\). The geodesic is \(C^1\) \cite{Martin1985}. Off \(\mathcal{M}\) this also
follows from the smoothness of the metric in \(F_1\) and in \(F_2\).

\medskip
\noindent\emph{Step 1. The geodesic stays in \(\overline{F_1}\).}
Suppose that \(\gamma\) meets \(F_2\). Let \(u_1\) be the point where \(\gamma\) first
enters \(F_2\), and let \(u_2\) be the point where it returns to \(\mathcal{M}\).
The subarc of \(\gamma\) between \(u_1\) and \(u_2\) has its endpoints on \(\mathcal{M}\)
and contains points of \(F_2\), so by the equality case of
Lemma~\ref{lem:geodesic-on-medial-axis-strip} it is strictly longer than the
segment \([u_1,u_2]\subset\mathcal{M}\). Replacing it by this segment gives a curve
from \(p\) to \(q\) strictly shorter than \(\gamma\), which contradicts the
minimality of \(\gamma\). Hence \(\gamma\subset\overline{F_1}\).

\medskip
\noindent\emph{Step 2. The case \(\gamma\cap\mathcal{M}=\varnothing\).}
Then \(\gamma\subset F_1\). On the open set \(F_1\) the two metrics have the same
density, so \(\gamma\) is locally length minimizing for \(\rho_{F_1}\), and hence
it is a geodesic arc of the hyperbolic metric of the half-plane
\(\{\Im z > -h\}\). Since a hyperbolic geodesic through two points of a half-plane
is unique, we get \(\gamma=J_{\rho_{F_1}}[p,q]\). It remains to decide when this
arc avoids \(\mathcal{M}\).
If \(\Re p=\Re q\), then \(\gamma\) is the vertical segment, which avoids
\(\mathcal{M}\), and \(\Re w_p^R>\Re w_q^L\). Assume therefore that \(\Re p<\Re q\), write
\(d=\Re q-\Re p\), and let \((\xi,-h)\) be the center of the circle through
\(p\) and \(q\) orthogonal to \(\Im z =-h\). From
\(|p-(\xi-ih)|^2=|q-(\xi-ih)|^2\) we get
\(\xi=\Re p+(d^2+\tau_p^2-\tau_q^2)/(2d)\), where
\(\tau_p\) and
\(\tau_q\) are as in~\ref{nsec:stripbehavior}. The arc \(J_{\rho_{F_1}}[p,q]\) meets \(\mathcal{M}\) exactly when its top point
lies on the arc and at or above \(\mathcal{M}\) i.e. 
\(\Re p+\tau_p\le \xi\le\Re q\). By the formula for \(\xi\), the first inequality
is equivalent to \(d\ge\tau_p+\tau_q\) or to \(d\le\tau_p-\tau_q\), and the
second is equivalent to \(d^2\ge\tau_p^2-\tau_q^2\). The alternative
\(d\le\tau_p-\tau_q\) contradicts \(d^2\ge\tau_p^2-\tau_q^2\), since then
\(\tau_p>\tau_q\) and
\(d^2\le(\tau_p-\tau_q)^2<\tau_p^2-\tau_q^2\). Hence the two inequalities
together are equivalent to \(d\ge\tau_p+\tau_q\). This is the same as
\(\Re w_p^R\le\Re w_q^L\), since \(\Re w_p^R=\Re p+\tau_p\) and
\(\Re w_q^L=\Re q-\tau_q\). Consequently \(J_{\rho_{F_1}}[p,q]\) avoids
\(\mathcal{M}\) exactly when \(\Re w_p^R>\Re w_q^L\), and in that case
\(\gamma=J_{\rho_{F_1}}[p,q]\).

\medskip
\noindent\emph{Step 3. The case \(\gamma\cap\mathcal{M}\neq\varnothing\).}
At every point of \(\gamma\cap\mathcal{M}\) the tangent of \(\gamma\) is horizontal, because
\(\gamma\subset\overline{F_1}\) and \(\gamma\) is \(C^1\). Hence every component of
\(\gamma\cap\mathcal{M}\) is a segment of \(\mathcal{M}\), possibly degenerate. If \(\gamma\cap\mathcal{M}\)
had two components, the subarc of \(\gamma\) between consecutive components would
lie in \(F_1\) with both endpoints on \(\mathcal{M}\), and by the equality case of
Lemma~\ref{lem:geodesic-on-medial-axis-strip} it would be strictly longer
than the corresponding segment of \(\mathcal{M}\), contradicting the minimality of
\(\gamma\). Therefore \(\gamma\cap\mathcal{M}=[w_1,w_2]\) for some \(w_1,w_2\in\mathcal{M}\) with
\(\Re w_1\le\Re w_2\), where the interval \([w_1,w_2]\) may degenerate to a
single point.

The arc of \(\gamma\) from \(p\) to \(w_1\) lies in \(F_1\) and is tangent to
\(\mathcal{M}\) at \(w_1\). A circle orthogonal to \(\Im z =-h\) that passes through
\(p\) and is tangent to \(\mathcal{M}\) at \(w_1\) is one of the two tangent circles
of Lemma~\ref{lem:tangent-point}, so \(w_1\) is either \(w_p^L\) or \(w_p^R\).
The segment \([w_1,w_2]\) is traversed from left to right. If \(\Re w_1 < \Re w_2\),
then \(w_1=w_p^R\), since the arc from \(p\) to \(w_p^L\) arrives moving to
the left and would create a cusp at \(w_1\), contradicting the \(C^1\)
smoothness of \(\gamma\). If \(w_1=w_2\), the segment is degenerate, and the
\(C^1\) smoothness of \(\gamma\) forces the arc from \(w_1\) to \(q\) to depart
in the direction of arrival. The arc from \(p\) to \(w_p^L\) arrives moving
to the left, while the arc from \(w_q^R\) to \(q\) is the one that departs
moving to the left, so \(w_1=w_p^L\) would give \(w_1=w_q^R\), that is
\(\Re p-\tau_p=\Re q+\tau_q\), which is impossible because
\(\Re p\le\Re q\) and \(\tau_p,\tau_q>0\). Hence \(w_1=w_p^R\) in both
cases. The same argument at \(w_2\) shows that the arc from \(w_2\) to \(q\)
departs moving to the right, and therefore \(w_2=w_q^L\). In the
exceptional case \(w_1=w_2\) the two tangent circles \(\mathcal{C}_R(p)\) and \(\mathcal{C}_L(q)\)
coincide and the segment is degenerate, and the formula below still applies. Thus
\(\gamma=J_{\rho_{F_1}}[p,w_p^R]\cup[w_p^R,w_q^L]\cup J_{\rho_{F_1}}[w_q^L,q]\)
and \(\Re w_p^R\le\Re w_q^L\).

It remains to match the two cases with the criterion. If
\(\Re w_p^R\le\Re w_q^L\), then by Step 2 the arc \(J_{\rho_{F_1}}[p,q]\) meets
\(\mathcal{M}\), so \(\gamma\cap\mathcal{M}\neq\varnothing\), and Step 3 gives the stated form
of \(\gamma\). If \(\Re w_p^R>\Re w_q^L\), then by Step 3 the touching case cannot
occur, hence \(\gamma\cap\mathcal{M}=\varnothing\), and Step 2 gives
\(\gamma=J_{\rho_{F_1}}[p,q]\).
\end{proof}

\begin{cor}\label{cor:no-touch-strip}
Under the assumptions of Lemma~\ref{lem:same-side-touch-strip}, if
\(\Re w_p^R>\Re w_q^L\), then \(J_{k_{S_h}}[p,q]=J_{\rho_{F_1}}[p,q]\), and this
hyperbolic geodesic avoids \(\mathcal{M}\).
\end{cor}

    In \cite{Linden}, the existence of the point is shown by the Intermediate
Value Theorem, which gives no explicit value. In the strip domain the point
is characterized as the unique root in \((x_1,x_2)\) of the explicit cubic
equation of Lemma~\ref{lem:strip_case_5}.

    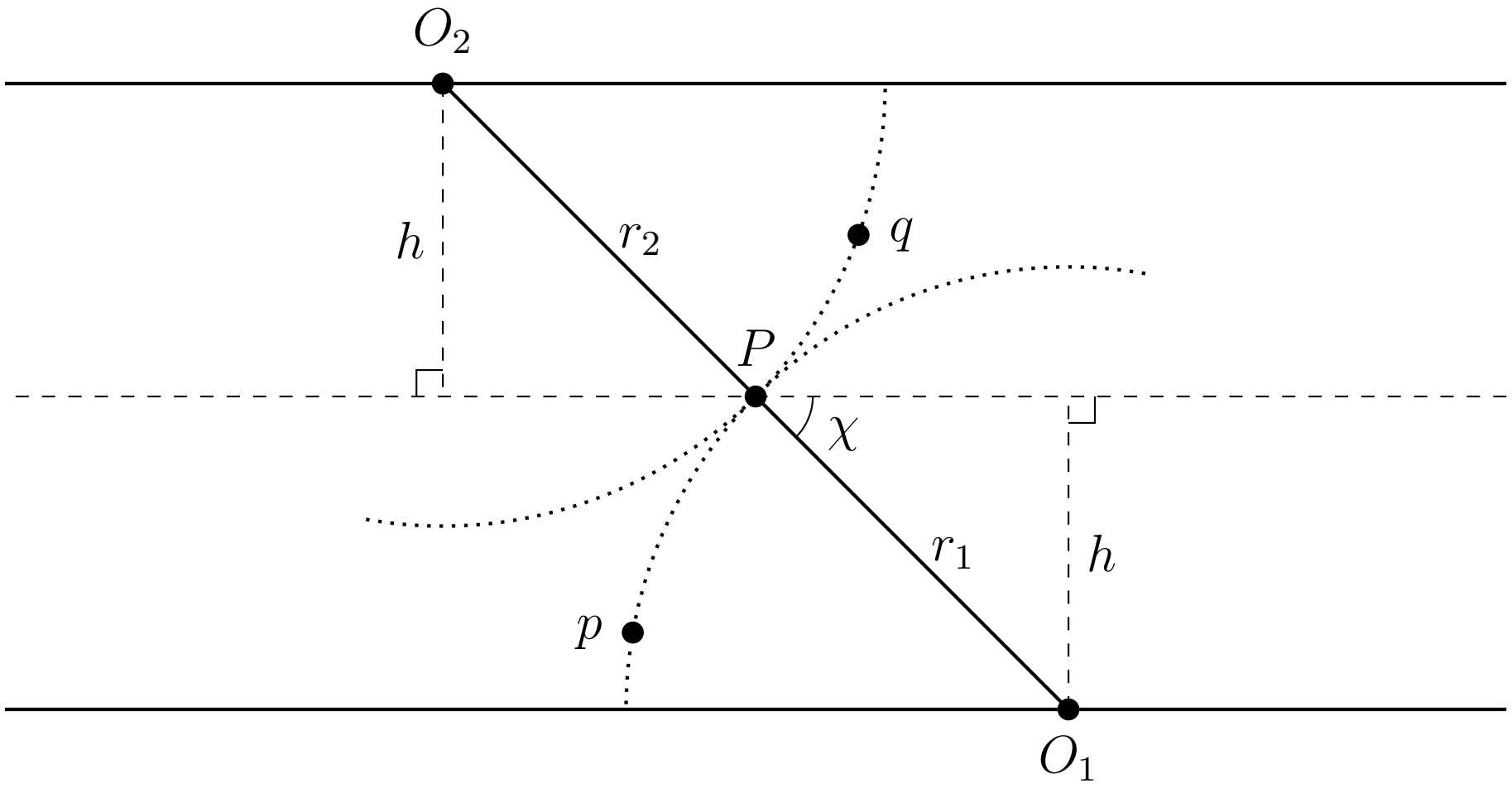
\begin{figure}[htbp]
        \centering
        	\begin{tikzpicture}[scale=1]
    		%--BASIC SHAPE---------------------
    		%------DEFINITIONS-----------------
    		\def\h{2.5}; % height of the strip 2h
    		\def\blength{12}; % length of the displayed domain boundaries and x-axis
    		\def\thet{45}; % angle theta
    		\def\ra{{\h/sin(\thet)}}; % radius of the circles
    		\def\aza{170}; %angle of z_1 w.r.t. O_1
    		\def\azb{340}; %angle of z_2 w.r.t. O_2
    		\coordinate (p) at (0:0); % point P=(0,0)
    		\coordinate (o1) at (-\thet:\ra); % point O_1
    		\coordinate (o2) at (180-\thet:\ra); % point O_2
    		\coordinate (o1x) at ($(o1)+(90:\h)$); % projection of O_1 to x-axis
    		\coordinate (o2x) at ($(o2)-(90:\h)$); % projection of O_2 to x-axis
    		\coordinate (z1) at ($(o1)+(\aza:\ra)$); %point z_1
    		\coordinate (z2) at ($(o2)+(\azb:\ra)$); %point z_2
    		\coordinate (xr) at (0:\blength*0.5); % right end of x-axis, needed to draw theta angle
    		\coordinate (xl) at (180:\blength*0.5); % left end of x-axis
    		\coordinate (ur) at (\blength*0.5,\h); % right end of upper boundary
    		\coordinate (ul) at (-\blength*0.5,\h); % left end of upper boundary
    		\coordinate (lr) at (\blength*0.5,-\h); % right end of lower boundary
    		\coordinate (ll) at (-\blength*0.5,-\h); % left end of lower boundary
    		%-------LINES-----------------------
    		\draw[thick] (ur) -- (ul); % upper boundary
    		\draw[thick] (lr) -- (ll); % lower boundary
    		\draw[dashed] (xr) -- (xl); % x-axis
    		\draw[thick] (p) -- (o1) node[midway, right] {$r_1$}; % line segment from P to O_1
    		\draw[thick] (p) -- (o2) node[midway, right] {$r_2$}; % line segment from P to O_2
    		\draw[thick, dotted] ($(o1)+(80:\ra)$) arc (80:180:\ra); % circle segment with centre O_1
    		\draw[thick, dotted] ($(o2)-(80:\ra)$) arc (260:360:\ra); % circle segment with centre O_2
    		\draw[dashed] (o1) -- (o1x) node[midway, right] {$h$}; % length h from O_1 to x-axis
    		\draw[dashed] (o2) -- (o2x) node[midway, left] {$h$}; % length h from O_2 to x-axis
    		%-------NODES-----------------------
    		\draw \foreach \x in {(p),(o1),(o2),(z1),(z2)} {
    			\x node[circle, fill=black, inner sep=0pt, minimum width=5pt] {} }; % black nodes
    		%--END OF BASIC SHAPE---------------
    		%-----------------------------------
    		%--LABELS--------------------
    		\node at (p) [above = 1mm of p] {$P$};
    		\node at (o1) [below = .7mm of o1] {$O_1$};
    		\node at (o2) [above = 1mm of o2] {$O_2$};
    		\node at (z1) [left = 1mm of z1] {$p$};
    		\node at (z2) [right = 1mm of z2] {$q$};
    		%--ANGLES---------------------------
    		\draw pic [draw, angle radius=13 pt] {angle=o1--p--xr}; % angle theta
    		\draw ($(p) + (0.7,-.3)$) node[] {$\chi$}; %  theta label
    		\draw pic [draw, angle radius = 6 pt] {right angle=xr--o1x--o1}; % right angle from x-axis to O_1
    		\draw pic [draw, angle radius = 6 pt] {right angle=xl--o2x--o2}; % right angle from x-axis to O_2
    	\end{tikzpicture}
        \caption{The two circles of Lemma~\ref{lem:strip_case_5}, tangent to each other at \(P\) on \(\mathcal{M}\).}
        \label{fig:strip_case_5}
    \end{figure}
    \begin{lem}\label{lem:strip_case_5}
Let \(p=x_1+iy_1\in F_1\) and \(q=x_2+iy_2\in F_2\)
so that \(-h < y_1 < 0 < y_2 < h\) and assume \(x_1 < x_2\). For
\(P=a\in\mathcal{M}\), let \(\mathcal{K}_1(P)\) be the unique circle through \(p\) and
\(P\) orthogonal to the boundary \(\Im z =-h\), and let \(\mathcal{K}_2(P)\) be the unique
circle through \(q\) and \(P\) orthogonal to the boundary \(\Im z =h\).

Then there exists a unique point \(P=a \in \mathcal{M}\) with \(x_1 < a < x_2\)
such that \(\mathcal{K}_1(P)\) and \(\mathcal{K}_2(P)\) are tangent to each other at \(P\).
Equivalently, the curve
\(\gamma = J_{\rho_{F_1}}[p, P] \cup J_{\rho_{F_2}}[P, q]\) is differentiable
at \(P\), where \(\rho_{F_1}\) and \(\rho_{F_2}\) denote the hyperbolic
metrics of the half-planes \(\{\Im z >-h\}\) and \(\{\Im z <h\}\), respectively. The two
arcs \(J_{\rho_{F_1}}[p,P]\) and \(J_{\rho_{F_2}}[P,q]\) stay in
\(\overline{F_1}\) and \(\overline{F_2}\) exactly when
\(\Re w_q^L \le \Re w_p^R\), and in this case 
\(\Re w_q^L \le a \le \Re w_p^R\). If \(\Re w_q^L<\Re w_p^R\), then in fact \(\Re w_q^L<a<\Re w_p^R\). Moreover, \(a\)
satisfies the cubic equation
\begin{equation} \label{eq:strip_case_5_cubic}
a^3-\frac 3 2(x_1+x_2)a^2+ \frac 1 2(\Pi_1+\Pi_2+4x_1x_2)a-\frac 1 2(\Pi_1x_2+\Pi_2x_1)=0,
\end{equation}
where \(\Pi_1=x_1^2+y_1^2+2hy_1\) and \(\Pi_2=x_2^2+y_2^2-2hy_2\). If \(x_1=x_2\),
then the two circles degenerate to the vertical line through \(p\) and \(q\),
the tangency point is \(P=x_1\), and the cubic is satisfied by
\(a=x_1=x_2\).
\end{lem}

\begin{proof}
We first assume that \(P\) is the origin \(O=0\). Since the circles \(\mathcal{K}_1\)
and \(\mathcal{K}_2\) are tangent to each other at \(O\) and orthogonal to the
boundaries \(\Im z=-h\) and \(\Im z=h\), their centers \(O_1,O_2\) lie on these lines, respectively, and the points \(O_1,O,O_2\) are
collinear. Write \(O_1=h\cot\chi-ih\) and \(O_2=-h\cot\chi+ih\) for
some \(\chi\in(-\frac\pi2,\frac\pi2]\setminus\{0\}\). For \(\chi>0\) the
ray \(\overrightarrow{OO_1}\) forms the angle \(\chi\) with the positive
real axis, measured clockwise as in Figure~\ref{fig:strip_case_5}. Hence
\begin{equation}\label{strip_case_5_123}
|p-O_1|=r_1=|O_1|,\qquad |q-O_2|=r_2=|O_2|,\qquad
r_1=r_2=\frac h{|\sin\chi|}.
\end{equation}
Expanding \(|p-O_1|^2=|O_1|^2\) and \(|q-O_2|^2=|O_2|^2\), we obtain
\begin{equation}\label{strip_case_5_origin_eq}
\frac {x_1^2+y_1^2+2y_1h} {2x_1h}=\cot\chi
=\frac {x_2^2+y_2^2-2y_2h} {-2x_2h}.
\end{equation}
For an arbitrary point \(P=a\) the horizontal translation
\(z \mapsto z - a\) turns \(p\) and \(q\) into
\((x_1-a)+iy_1\) and \((x_2-a)+iy_2\), which is the case \(P=O\). Taking
\(x_1-a\) and \(x_2-a\) in place of \(x_1\) and \(x_2\) in
\eqref{strip_case_5_origin_eq} gives
\[
\frac{(x_1-a)^2+y_1^2+2y_1h}{2(x_1-a)h}
=\frac{(x_2-a)^2+y_2^2-2y_2h}{-2(x_2-a)h}.
\]
Since \(h \neq 0\) and \(x_1 < a < x_2\), expanding and simplifying this
equation yields \eqref{eq:strip_case_5_cubic}.

It remains to locate the root. Define
\[
f(a)=a^3-\frac32(x_1+x_2)a^2+\frac12(\Pi_1+\Pi_2+4x_1x_2)a-\frac12(\Pi_1x_2+\Pi_2x_1).
\]
A direct computation gives
\(f(x_1)=\tfrac12(x_1-x_2)y_1(y_1+2h)\) and
\(f(x_2)=\tfrac12(x_2-x_1)y_2(y_2-2h)\). Since \(x_1<x_2\), we have
\(x_1-x_2<0\) and \(x_2-x_1>0\). Since \(-h<y_1<0<y_2<h\), we have
\(y_1(y_1+2h)<0\) and \(y_2(y_2-2h)<0\). Therefore
\(f(x_1)f(x_2)<0\), and the Intermediate Value Theorem gives at least one
root in \((x_1,x_2)\). Moreover \(f(a)\to-\infty\) as \(a\to-\infty\) and
\(f(a)\to+\infty\) as \(a\to+\infty\), so the signs of \(f\) give one root
in each of the intervals \((-\infty,x_1)\), \((x_1,x_2)\) and \((x_2,\infty)\).
Therefore, exactly one root
lies in \((x_1,x_2)\). This root gives the point~\(P\).

It remains to locate the root relative to the tangency points. 
Recall that \(\Re w_p^R=x_1+\tau_p\) and \(\Re w_q^L=x_2-\tau_q\), where
\(\tau_p=\sqrt{-y_1(y_1+2h)}\) and \(\tau_q=\sqrt{y_2(2h-y_2)}\).
Let \(\xi_1(a)\) and \(\xi_2(a)\)
be the \(x\)-coordinates of the centers of \(\mathcal{K}_1(P)\) and \(\mathcal{K}_2(P)\). The two
circles are tangent at \(P\) exactly when \(O_1,P,O_2\) are collinear, which
is equivalent to \(\xi_1(a)+\xi_2(a)=2a\), that is \(\phi(a)=\psi(a)\), where
\[\phi(a)=\frac{\tau_p^2-(a-x_1)^2}{2(a-x_1)} \text{ and }
\psi(a)=\frac{\tau_q^2-(x_2-a)^2}{2(x_2-a)}.\] The function \(\phi\) is
positive exactly on \((x_1,\Re w_p^R)\), and \(\psi\) is positive exactly on
\((\Re w_q^L,x_2)\). The arc \(J_{\rho_{F_1}}[p,P]\) stays in \(\overline{F_1}\)
exactly when \(a\le \Re w_p^R\), and the arc \(J_{\rho_{F_2}}[P,q]\) stays in
\(\overline{F_2}\) exactly when \(a\ge \Re w_q^L\). If \(\Re w_q^L\le\Re w_p^R\),
then the root cannot lie above \(\Re w_p^R\) and cannot lie below \(\Re w_q^L\),
because \(\phi\) and \(\psi\) agree at the root. Hence \(\Re w_q^L\le a\le \Re w_p^R\), and \(\gamma\) is a \(C^1\) curve in \(S_h\).
If \(\Re w_q^L<\Re w_p^R\), then in fact \(\Re w_q^L<a<\Re w_p^R\), since \(a=\Re w_q^L\)
would give \(\psi(a)=0\), hence \(\phi(a)=0\), \(a=\Re w_p^R\), and the
same argument excludes \(a=\Re w_p^R\). If
\(\Re w_q^L>\Re w_p^R\), the same argument gives
\(\Re w_p^R\le a\le \Re w_q^L\), and neither arc stays in its half-strip.
\end{proof}

    \begin{rem}
        In practical applications, we recommend using numerical methods or computer algebra systems to solve \eqref{eq:strip_case_5_cubic} and directly obtain the tangency point \(P\).
    \end{rem}

    Finally, we summarize the behavior for all types of quasihyperbolic geodesics in strip domain.

    \begin{thm}\label{thm:geodesics-strip-classification}
Let \(F_1, F_2\) and \(w_z^R, w_z^L\) be as stated in~\ref{nsec:stripbehavior},
let \(\rho_{F_1}\) and \(\rho_{F_2}\)
denote the hyperbolic metrics of the half-planes \(\{\Im z>-h\}\) and
\(\{\Im z<h\}\), and let \(p, q \in S_h\) be two distinct points with
\(\Re p \le \Re q\).
The quasihyperbolic geodesic \(J_{k_{S_h}}[p,q]\) is classified
into the following cases.

\begin{enumerate}[(i)]
\item \emph{On the axis.} Let \(p, q \in \mathcal{M}\). Then \(J_{k_{S_h}}[p,q] = [p,q]\).

\item \emph{Point on the axis.} Let \(p \in \mathcal{M}\) and \(q \in F_1\). If
\(\Re p \le \Re w_q^L\), then
\(J_{k_{S_h}}[p,q] = [p,w_q^L] \cup J_{\rho_{F_1}}[w_q^L,q]\). If
\(\Re p > \Re w_q^L\), then \(J_{k_{S_h}}[p,q] = J_{\rho_{F_1}}[p,q]\). Let
\(p \in F_1\) and \(q \in \mathcal{M}\). If \(\Re w_p^R \le \Re q\), then
\(J_{k_{S_h}}[p,q] = J_{\rho_{F_1}}[p,w_p^R] \cup [w_p^R,q]\). If
\(\Re w_p^R > \Re q\), then \(J_{k_{S_h}}[p,q] = J_{\rho_{F_1}}[p,q]\). The cases
with \(F_2\) in place of \(F_1\) follow by reflection in \(\mathcal{M}\). This case
is the concatenation of a segment of \(\mathcal{M}\) as in Case (i) with an arc as
in Cases (iii) and (iv), so it adds no new geometry.

\item \emph{Same side, avoiding the axis.} Let \(p, q \in F_1\) (or
\(p, q \in F_2\)) and \(\Re w_p^R > \Re w_q^L\). Then the geodesic does not
touch \(\mathcal{M}\), and it coincides with the hyperbolic geodesic in the
half-plane, that is \(J_{k_{S_h}}[p,q] = J_{\rho_{F_1}}[p,q]\), with
\(\rho_{F_2}\) in place of \(\rho_{F_1}\) when \(p,q\in F_2\).

\item \emph{Same side, touching the axis.} Let \(p, q \in F_1\) (or
\(p, q \in F_2\)) and \(\Re w_p^R \le \Re w_q^L\). Then the geodesic touches
\(\mathcal{M}\) along a straight segment, that is
\(J_{k_{S_h}}[p,q] = J_{\rho_{F_1}}[p, w_p^R] \cup [w_p^R, w_q^L] \cup J_{\rho_{F_1}}[w_q^L, q]\),
with \(F_2\) and \(\rho_{F_2}\) in place of \(F_1\) and \(\rho_{F_1}\) when
\(p,q\in F_2\).

\item \emph{Opposite sides.} Let \(p \in F_1\) and \(q \in F_2\), with
\(\Re p \le \Re q\). The case \(p \in F_2\), \(q \in F_1\) follows by
reflection in \(\mathcal{M}\).
\begin{itemize}
\item[(a)] If \(\Re w_p^R \le \Re w_q^L\), the geodesic touches \(\mathcal{M}\)
along a segment, that is
\(J_{k_{S_h}}[p,q] = J_{\rho_{F_1}}[p, w_p^R] \cup [w_p^R, w_q^L] \cup J_{\rho_{F_2}}[w_q^L, q]\).
\item[(b)] If \(\Re w_p^R > \Re w_q^L\), the geodesic meets \(\mathcal{M}\) in a
single point \(P = a \in \mathcal{M}\), and the two arcs are tangent to each
other at \(P\), that is
\(J_{k_{S_h}}[p,q] = J_{\rho_{F_1}}[p,P] \cup J_{\rho_{F_2}}[P,q]\). Write
\(p=x_1+iy_1\) and \(q=x_2+iy_2\). By
Lemma~\ref{lem:strip_case_5} the abscissa \(a\) is the unique root of
\eqref{eq:strip_case_5_cubic} in the interval \((x_1,x_2)\), and  \(\Re w_q^L < a < \Re w_p^R\). If \(x_1=x_2\), then \(a=x_1=x_2\) and the
geodesic is the vertical segment.
\end{itemize}
\end{enumerate}
\end{thm}

\begin{proof}
Case (i) is Lemma \ref{lem:geodesic-on-medial-axis-strip}.

Case (ii) is Lemma~\ref{lem:same-side-touch-strip} in the degenerate cases
\(\Im p=0\) and \(\Im q=0\), where \(w_p^L=w_p^R=p\) and
\(w_q^L=w_q^R=q\), respectively.

For points on the same side, Cases (iii) and (iv) are Corollary
\ref{cor:no-touch-strip} and Lemma \ref{lem:same-side-touch-strip}.

Finally, let \(p\in F_1\) and \(q\in F_2\), and write \(\gamma = J_{k_{S_h}}[p,q]\). The geodesic crosses \(\mathcal{M}\). By
the replacement argument, the intersection \(\gamma\cap\mathcal{M}\) is either a segment
of \(\mathcal{M}\) or a single point. If it is a segment \([u_1,u_2]\), the arc
from \(p\) to \(u_1\) and the arc from \(u_2\) to \(q\) are tangent to
\(\mathcal{M}\), which forces \(u_1=w_p^R\) and \(u_2=w_q^L\), and the order of the
segment gives \(\Re w_p^R\le\Re w_q^L\). This is Case (a). If the
intersection is a single point \(P\), the two arcs are tangent to each other
at \(P\), so \(P\) is the point of Lemma~\ref{lem:strip_case_5}, and by that
lemma the two arcs stay in \(\overline{F_1}\) and \(\overline{F_2}\) exactly
when \(\Re w_q^L\le\Re w_p^R\). Hence a single crossing point is possible
exactly when \(\Re w_p^R \geq \Re w_q^L\), and in this case 
\(\gamma=J_{\rho_{F_1}}[p,P]\cup J_{\rho_{F_2}}[P,q]\). This is Case (b). The two
alternatives are exclusive, so Case (a) holds exactly when
\(\Re w_p^R\le\Re w_q^L\) and Case (b) exactly when
\(\Re w_p^R>\Re w_q^L\).
\end{proof}
The five cases of Theorem~\ref{thm:geodesics-strip-classification} are
illustrated in Figure~\ref{fig:strip-cases}.

\begin{figure}[htbp]
    		\begin{subfigure}[b]{0.3\linewidth}
			\centering
			\begin{tikzpicture}[scale=0.6]
				%--BASIC SHAPE---------------------
				%------DEFINITIONS-----------------
				\def\h{2.5}; % height of the strip 2h
				\def\blength{8}; % length of the displayed domain boundaries and x-axis
				\coordinate (z1) at (-2,0); % left point on x-axis
				\coordinate (z2) at (2,0); % right point on x-axis
				\coordinate (xr) at (0:\blength*0.5); % right end of x-axis
				\coordinate (xl) at (180:\blength*0.5); % left end of x-axis
				\coordinate (ur) at (\blength*0.5,\h); % right end of upper boundary
				\coordinate (ul) at (-\blength*0.5,\h); % left end of upper boundary
				\coordinate (lr) at (\blength*0.5,-\h); % right end of lower boundary
				\coordinate (ll) at (-\blength*0.5,-\h); % left end of lower boundary
				%-------LINES-----------------------
				\draw[thick] (ur) -- (ul); % upper boundary
				\draw[thick] (lr) -- (ll); % lower boundary
				\draw[dashed] (xr) -- (xl); % x-axis
				\draw[very thick] (z1) -- (z2); % geodesic from z1 to z2
				%-------NODES-----------------------
				\draw \foreach \x in {(z1),(z2)} {
					\x node[circle, fill=black, inner sep=0pt, minimum width=5pt] {} }; % black nodes 
				%--END OF BASIC SHAPE---------------
			\end{tikzpicture}
			\caption{Case (i), both points lie on the medial axis.}
		\end{subfigure}
		\hfill
		\begin{subfigure}[b]{0.3\linewidth}
			\centering
			\begin{tikzpicture}[scale=0.6]
				%--BASIC SHAPE---------------------
				%------DEFINITIONS-----------------
				\def\h{2.5}; % height of the strip 2h
				\def\blength{8}; % length of the displayed domain boundaries and x-axis
				\coordinate (z1) at (0,1.7); % top point
				\coordinate (z2) at (0,-1.7); % bottom point
				\coordinate (xr) at (0:\blength*0.5); % right end of x-axis
				\coordinate (xl) at (180:\blength*0.5); % left end of x-axis
				\coordinate (ur) at (\blength*0.5,\h); % right end of upper boundary
				\coordinate (ul) at (-\blength*0.5,\h); % left end of upper boundary
				\coordinate (lr) at (\blength*0.5,-\h); % right end of lower boundary
				\coordinate (ll) at (-\blength*0.5,-\h); % left end of lower boundary
				%-------LINES-----------------------
				\draw[thick] (ur) -- (ul); % upper boundary
				\draw[thick] (lr) -- (ll); % lower boundary
				\draw[dashed] (xr) -- (xl); % x-axis
				\draw[very thick] (z1) -- (z2); % geodesic from z1 to z2
				%-------NODES-----------------------
				\draw \foreach \x in {(z1),(z2)} {
					\x node[circle, fill=black, inner sep=0pt, minimum width=5pt] {} }; % black nodes 
				%--END OF BASIC SHAPE---------------
			\end{tikzpicture}
			\caption{The vertical segment, the case \(\Re p=\Re q\) in Case (v).}
		\end{subfigure}
		\hfill
		\begin{subfigure}[b]{0.3\linewidth}
				\centering
			\begin{tikzpicture}[scale=0.6]
				%--BASIC SHAPE---------------------
				%------DEFINITIONS-----------------
				\def\h{2.5}; % height of the strip 2h
				\def\blength{8}; % length of the displayed domain boundaries and x-axis
				\def\ra{0.7*\h}; % radius of the circle
				\coordinate (c1) at (0,-\h); % center of circle on bottom boundary
				\coordinate (z1) at ($(c1)+(155:\ra)$); % left point
				\coordinate (z2) at ($(c1)+(40:\ra)$); % right point
				\coordinate (xr) at (0:\blength*0.5); % right end of x-axis
				\coordinate (xl) at (180:\blength*0.5); % left end of x-axis
				\coordinate (ur) at (\blength*0.5,\h); % right end of upper boundary
				\coordinate (ul) at (-\blength*0.5,\h); % left end of upper boundary
				\coordinate (lr) at (\blength*0.5,-\h); % right end of lower boundary
				\coordinate (ll) at (-\blength*0.5,-\h); % left end of lower boundary
				%-------LINES-----------------------
				\draw[thick] (ur) -- (ul); % upper boundary
				\draw[thick] (lr) -- (ll); % lower boundary
				\draw[dashed] (xr) -- (xl); % x-axis
				\draw[thick, dotted] ($(c1)+(0:\ra)$) arc (0:180:\ra); % circle segment with centre c1
				\draw[very thick] (z2) arc (40:155:\ra); % geodesic segment from z2 to z1
				%-------NODES-----------------------
				\draw \foreach \x in {(z1),(z2)} {
					\x node[circle, fill=black, inner sep=0pt, minimum width=5pt] {} }; % black nodes 
				%--END OF BASIC SHAPE---------------
				%-----------------------------------
				%--ANGLES---------------------------
				\coordinate (t) at ($(c1)+(0:\ra)$); % where the circle touches the bottom boundary
				\coordinate (ty) at ($(t)+(90:1)$); % for drawing the right angle at t
				\draw pic [draw, angle radius = 6 pt] {right angle=c1--t--ty}; % right angle of the circle touching the bottom boundary
			\end{tikzpicture}
			\caption{Case (iii), both points lie in \(F_1\) and the geodesic avoids the medial axis.}
		\end{subfigure}
		\begin{subfigure}[b]{0.45\linewidth}
		\centering
		\begin{tikzpicture}[scale=0.65]
			%--BASIC SHAPE---------------------
			%------DEFINITIONS-----------------
			\def\h{3}; % height of the strip 2h
			\def\blength{11}; % length of the displayed domain boundaries and x-axis
			\coordinate (c1) at (-2,\h); % center of circle on top boundary
			\coordinate (c2) at (0,-\h); % center of left circle on bottom boundary
			\coordinate (c3) at (2,-\h); % center of right circle on bottom boundary
			\coordinate (z1) at ($(c1)+(200:\h)$); % point z1 on top circle
			\coordinate (z2) at ($(c2)+(150:\h)$); % point z2 on bottom left circle
			\coordinate (z3) at ($(c3)+(40:\h)$); % point z3 on bottom right circle
			\coordinate (xr) at (0:\blength*0.5); % right end of x-axis
			\coordinate (xl) at (180:\blength*0.5); % left end of x-axis
			\coordinate (ur) at (\blength*0.5,\h); % right end of upper boundary
			\coordinate (ul) at (-\blength*0.5,\h); % left end of upper boundary
			\coordinate (lr) at (\blength*0.5,-\h); % right end of lower boundary
			\coordinate (ll) at (-\blength*0.5,-\h); % left end of lower boundary
			%-------LINES-----------------------
			\draw[thick] (ur) -- (ul); % upper boundary
			\draw[thick] (lr) -- (ll); % lower boundary
			\draw[dashed] (xr) -- (xl); % x-axis
			\draw[thick, dotted] ($(c1)+(180:\h)$) arc (180:360:\h); % circle segment with centre c1
			\draw[thick, dotted] ($(c2)+(0:\h)$) arc (0:180:\h); % circle segment with centre c2
			\draw[thick, dotted] ($(c3)+(0:\h)$) arc (0:180:\h); % circle segment with centre c3
			\draw[very thick] (z1) arc (200:270:\h); % geodesic segment from z1 to medial axis
			\draw[very thick] ($(c2)+(0,\h)$) arc (90:150:\h); % geodesic segment from z2 to medial axis
			\draw[very thick] (z3) arc (40:90:\h); % geodesic segment from z3 to medial axis
			\draw[very thick] ($(c1)+(0,-\h)$) -- ($(c3)+(0,\h)$); % geodesic segment along the medial axis
			%-------NODES-----------------------
			\draw \foreach \x in {(z1),(z2),(z3)} {
				\x node[circle, fill=black, inner sep=0pt, minimum width=5pt] {} }; % black nodes 
			%--END OF BASIC SHAPE---------------
			%-----------------------------------
			%--ANGLES---------------------------
			\coordinate (t1) at ($(c1)+(0:\h)$); % where the top circle touches the top boundary
			\coordinate (t1y) at ($(t1)+(270:1)$); % for drawing the right angle at t1
			\draw pic [draw, angle radius = 6 pt] {right angle=c1--t1--t1y}; % right angle of the circle touching the top boundary
			\coordinate (t2) at ($(c2)+(180:\h)$); % where the left circle touches the bottom boundary
			\coordinate (t2y) at ($(t2)+(90:1)$); % for drawing the right angle at t2
			\draw pic [draw, angle radius = 6 pt] {right angle=c2--t2--t2y}; % right angle of the left circle touching the bottom boundary
			\coordinate (t3) at ($(c3)+(0:\h)$); % where the left circle touches the bottom boundary
			\coordinate (t3y) at ($(t3)+(90:1)$); % for drawing the right angle at t2
			\draw pic [draw, angle radius = 6 pt] {right angle=c3--t3--t3y}; % right angle of the left circle touching the bottom boundary
		\end{tikzpicture}
		\caption{The touching cases (iv) and (v)(a), two arcs joined by a segment of the medial axis.}
	\end{subfigure}
	\hfill
	\begin{subfigure}[b]{0.45\linewidth}
		\centering
		\begin{tikzpicture}[scale=0.65]
			%--BASIC SHAPE---------------------
			%------DEFINITIONS-----------------
			\def\h{3}; % height of the strip 2h
			\def\blength{10}; % length of the displayed domain boundaries and x-axis
			\def\thet{50}; % angle theta
			\def\ra{{\h/sin(\thet)}}; % radius of the circles
			\def\aza{165}; %angle of z_1 w.r.t. O_1
			\def\azb{335}; %angle of z_2 w.r.t. O_2
			\coordinate (p) at (0:0); % point P=(0,0)
			\coordinate (o1) at (-\thet:\ra); % point O_1
			\coordinate (o2) at (180-\thet:\ra); % point O_2
			\coordinate (z1) at ($(o1)+(\aza:\ra)$); %point z_1
			\coordinate (z2) at ($(o2)+(\azb:\ra)$); %point z_2
			\coordinate (xr) at (0:\blength*0.5); % right end of x-axis, needed to draw theta angle
			\coordinate (xl) at (180:\blength*0.5); % left end of x-axis
			\coordinate (ur) at (\blength*0.5,\h); % right end of upper boundary
			\coordinate (ul) at (-\blength*0.5,\h); % left end of upper boundary
			\coordinate (lr) at (\blength*0.5,-\h); % right end of lower boundary
			\coordinate (ll) at (-\blength*0.5,-\h); % left end of lower boundary
			%-------LINES-----------------------
			\draw[thick] (ur) -- (ul); % upper boundary
			\draw[thick] (lr) -- (ll); % lower boundary
			\draw[dashed] (xr) -- (xl); % x-axis
			\draw[dashed] (o1) -- (o2); % line segment from O_1 to O_2
			\draw[thick, dotted] ($(o1)+(80:\ra)$) arc (80:180:\ra); % circle segment with centre O_1
			\draw[thick, dotted] ($(o2)-(80:\ra)$) arc (260:360:\ra); % circle segment with centre O_2
			\draw[very thick] (p) arc (180-\thet:\aza:\ra); % geodesic segment from z_1 to P
			\draw[very thick] (p) arc (360-\thet:\azb:\ra); % geodesic segment from z_2 to P
			%-------NODES-----------------------
			\draw \foreach \x in {(z1),(z2)} {
				\x node[circle, fill=black, inner sep=0pt, minimum width=5pt] {} }; % black nodes 
			%--END OF BASIC SHAPE---------------
			%-----------------------------------
			%--ANGLES---------------------------
			\coordinate (cb) at ($(o1)+(180:\ra)$); % where the circle touches the bottom boundary
			\coordinate (cby) at ($(cb)+(90:1)$); % for drawing the right angle at cb
			\coordinate (ct) at ($(o2)+(0:\ra)$); % where the circle touches the top boundary
			\coordinate (cty) at ($(ct)+(270:1)$); % for drawing the right angle at ct
			\draw pic [draw, angle radius = 6 pt] {right angle=o1--cb--cby}; % right angle of the circle touching the bottom boundary
			\draw pic [draw, angle radius = 6 pt] {right angle=o2--ct--cty}; % right angle of the circle touching the top boundary
		\end{tikzpicture}
		\caption{Case (v)(b), two arcs tangent to each other at a single point of the medial axis.}
	    \end{subfigure}
        \caption{The five cases of the classification of quasihyperbolic geodesics
in the strip domain \(S_h\) of Theorem~\ref{thm:geodesics-strip-classification}.}
\label{fig:strip-cases}
    	\end{figure}
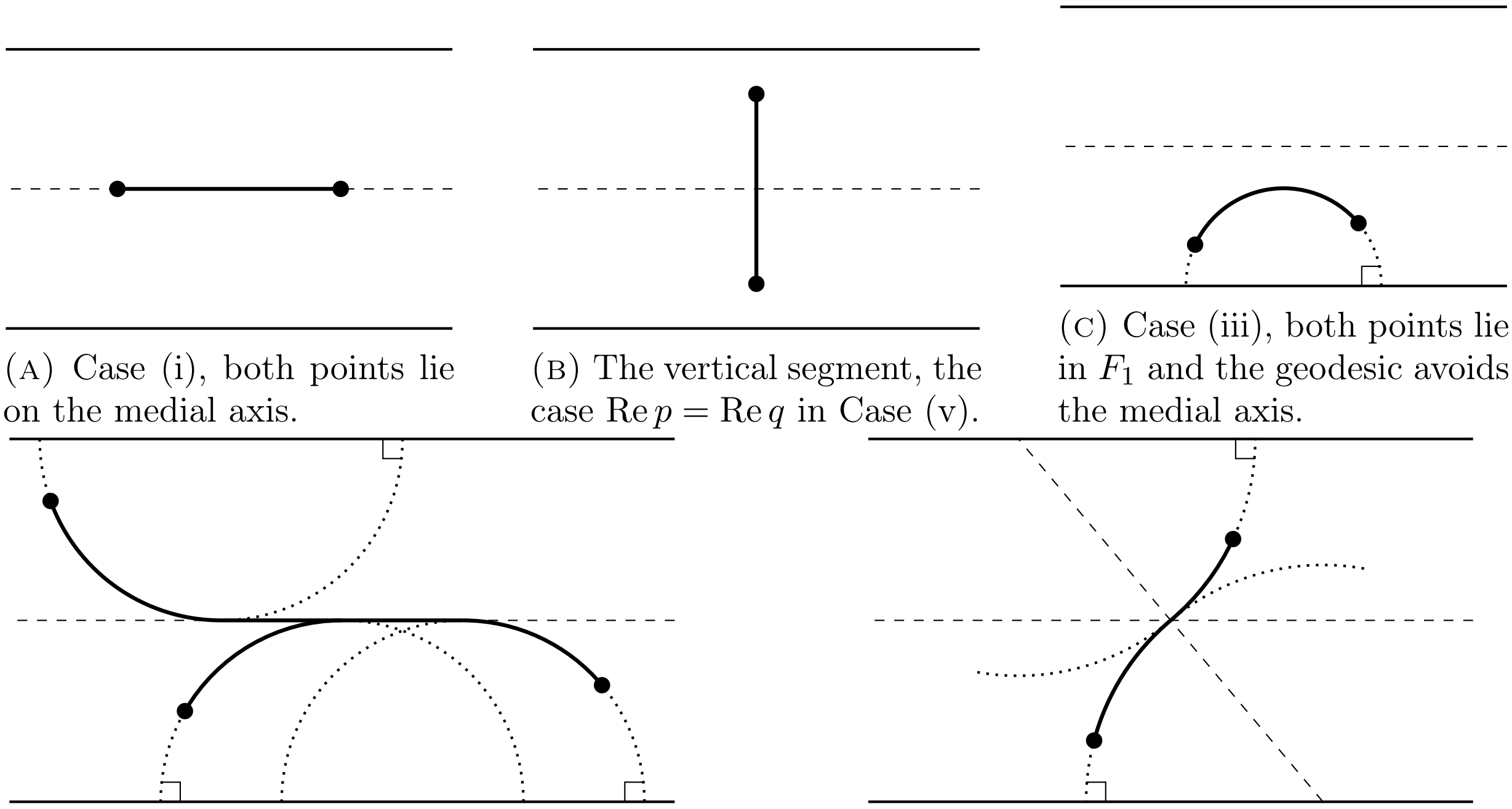

    We have now obtained complete classifications of geodesics in both the angle and strip domains respectively. Moreover, the two classifications are visibly similar, and the following natural question arises: is there an intrinsic relation behind the similar piecewise structural compositions of geodesics in these two distinct geometric domains? In order to give an answer, we consider two different mappings, in Sections~\ref{sec:conformal-correspondence} and~\ref{sec:coordinate-mapping}, and compare the resulting correspondences.
    \end{nonsec}

    \section[Classical Conformal Mapping]{Classical Conformal Mapping \(\Phi_h(z) : \Omega_\alpha \to S_h\)}
    \label{sec:conformal-correspondence}
    
    Since our aim is to relate the geodesic structure of the angle domain \(\Omega_\alpha\)
    to geodesic structure of the strip domain \(S_h\), we choose the classical conformal mapping
\begin{equation}\label{eq:Phi-def}
    \Phi_h(z)=\frac{2h}{\alpha}\log z-ih,\qquad z\in\Omega_\alpha.
    \end{equation}
    Up to translation and scaling, it is composed by two conformal mappings from angle domain to upper half plane, and from upper half plane to strip domain. Writing \(z=re^{i\theta}\) with \(\theta\in(0,\alpha)\)
    and \(\Phi_h(z)=u+iv\), we obtain
    \begin{equation}\label{eq:Phi-coords}
    u=\frac{2h}{\alpha}\ln r,\qquad v=\frac{2h}{\alpha}\theta-h .
    \end{equation}
    Thus \(\Phi_h\) is a bijection of \(\Omega_\alpha\) onto \(S_h\) that maps the lower
    component \(E=\Omega_{\alpha/2}\) onto the lower half-strip \(F_1\), the upper
    component \(F=\Omega_\alpha\setminus\overline{\Omega_{\alpha/2}}\) onto the upper
    half-strip \(F_2\), and the bisector \(\bisec\) onto the medial axis \(\mathcal{M}\).
    Since \(\Phi_h\) is conformal, it preserves angles. Consequently, the following properties are transported to \(S_h\): the tangency of geodesic arcs to the medial axis, the \(C^1\)-smoothness of
    the piecewise quasihyperbolic geodesics at their junction points, and the
    orthogonality to the boundary. Unfortunately, it does not preserve circular arcs, since circles orthogonal to the boundary ray \(\theta=0\) are mapped to transcendental
    curves that are not circles, even though the extension is still orthogonal to the boundary.
    
    \begin{rem}
A homeomorphism of a plane region that maps every circle to a circle is a
M\"obius transformation or a conjugate M\"obius transformation, see
\cite[Theorem~2]{caratheodory1937}. The map \(\Phi_h\) is neither, since it
involves the logarithm. Hence \(\Phi_h\) does not preserve circles.
\end{rem}
    
\begin{nonsec}{\bf Pullback and pushforward of metrics.}
Let \(f:X\to Y\) be a \(C^1\) map and let \(g\) be a metric on \(Y\) given
by a density \(\lambda_Y\), that is, \(ds_Y=\lambda_Y(w)\,|dw|\). The
\emph{pullback} \(f^*g\) is the metric on \(X\) defined by
\begin{equation}\label{eq:pullback-general}
(f^*g)_p(v_1,v_2)=g_{f(p)}\bigl(df_p(v_1),df_p(v_2)\bigr),
\qquad p\in X,\ v_1,v_2\in T_pX,
\end{equation}
see \cite[Ch.~13, pp.~330--331]{lee2013smooth}. If \(f\) is holomorphic,
then \(f^*g\) is conformal and at the level of densities
\begin{equation}\label{eq:pullback-def}
(f^*\lambda_Y)(z)=\lambda_Y\bigl(f(z)\bigr)\,|f'(z)|,
\end{equation}
that is, \(f^*g=\bigl(\lambda_Y\circ f\bigr)^2\,|f'|^2\,|dz|^2\). If \(f\) is
a diffeomorphism, the \emph{pushforward} of a metric \(g\) on \(X\) is
\(f_*g:=(f^{-1})^*g\), the unique metric on \(Y\) whose pullback is \(g\).
If \(f\) is a holomorphic diffeomorphism, at the level of densities
\begin{equation}\label{eq:pushforward-def}
(f_*\lambda)(w)=\lambda\bigl(f^{-1}(w)\bigr)\,\bigl|(f^{-1})'(w)\bigr|,
\end{equation}
where \(\lambda\) is the density of the metric on \(X\). In particular,
\(f:(X,g_X)\to(Y,g_Y)\) is an isometry if and only if \(g_X=f^*g_Y\).
\end{nonsec}
\begin{nonsec}{\bf Christoffel symbols and the conformal factor.}
We compare the geodesic equations of the quasihyperbolic metric of
\(\Omega_\alpha\) with those of the quasihyperbolic metric of \(S_h\) pulled back
by \(\Phi_h\). Both metrics are of the conformal form
\(ds^2=\lambda^2((dr)^2+r^2\,(d\theta)^2)\) on the lower component \(E\). On \(E\) we
have \(\ed_{\Omega_\alpha}(z)=r\sin\theta\), and by \eqref{eq:qh-density},
\eqref{eq:pullback-def}, and \eqref{eq:Phi-coords} the two densities in the
coordinates \((r,\theta)\) are
\begin{equation}\label{eq:two-densities}
\lambda_{\Omega_\alpha}(z)=\frac{1}{r\sin\theta},\qquad
\bigl(\Phi_h^*\lambda_{S_h}\bigr)(z)
=\lambda_{S_h}(\Phi_h z)\,|\Phi_h'(z)|
=\frac{1}{h+v}\cdot\frac{2h}{\alpha r}
=\frac{1}{r\theta},
\end{equation}
since \(h+v=\frac{2h}{\alpha}\theta\) and \(|\Phi_h'(z)|=\frac{2h}{\alpha r}\).
Substituting \(\ed=r\sin\theta\) and \(\ed=r\theta\) separately into
\eqref{eq:polar-christoffel-delta-r}--\eqref{eq:polar-christoffel-delta-theta}
yields the following Christoffel symbols
\[
\begin{array}{c|cccc}
& \Gamma^r_{rr} & \Gamma^r_{r\theta} & \Gamma^\theta_{rr} & \Gamma^\theta_{\theta\theta}\\
\hline
\ed=r\sin\theta & -\frac1r & -\cot\theta & \phantom{-}\frac{\cot\theta}{r^2} & -\cot\theta\\
\ed=r\theta & -\frac1r & -\frac1\theta & \phantom{-}\frac{1}{\theta r^2} & -\frac1\theta
\end{array}
\]
(all remaining symbols vanish). Equivalently, the geodesic equations
\eqref{eq:polar-qh-geodesic-r}--\eqref{eq:polar-qh-geodesic-theta} for the two
metrics differ exactly by replacing \(\cot\theta\) with \(1/\theta\).

The two rows of the table determine the conformal factor relating the two
metrics. Indeed, by \eqref{eq:polar-christoffel-r} and
\eqref{eq:polar-christoffel-theta}, for a conformal metric
\(\lambda^2((dr)^2+r^2\,(d\theta)^2)\) one has
\(\Gamma^r_{r\theta}=\partial_\theta \lambda/\lambda=(\ln\lambda)_\theta\). Hence,
writing \(\Phi_h^*\lambda_{S_h}=e^{\sigma}\lambda_{\Omega_\alpha}\) with
\(\sigma=\sigma(\theta)\), the difference of the two rows gives
\begin{equation}\label{eq:sigma-derivative}
\sigma'(\theta)=\Big(-\frac1\theta\Big)-(-\cot\theta)
=\cot\theta-\frac1\theta
=\frac{d}{d\theta}\ln\frac{\sin\theta}{\theta} ,
\end{equation}
and, normalizing by \(\sigma(0)=0\),
\begin{equation}\label{eq:sigma}
\sigma(\theta)=\ln\frac{\sin\theta}{\theta},\qquad\text{equivalently}\qquad
\Phi_h^*g_{S_h}=\Big(\frac{\sin\theta}{\theta}\Big)^2 g_{\Omega_\alpha} .
\end{equation}
\end{nonsec}

\begin{nonsec}{\bf The corrected metric and the isometry.}
Equation \eqref{eq:sigma} shows that the pullback of the quasihyperbolic metric
of \(S_h\) differs from the quasihyperbolic metric of \(\Omega_\alpha\) by the
conformal factor \(e^{2\sigma}\), that is, the density is changed by exactly
\(e^{\sigma}=\frac{\sin\theta}{\theta}\) under \(\Phi_h\). Hence we remove
this change and define the corrected metric to be the pushforward of the
angle-domain metric:
\begin{equation}\label{eq:corrected-metric-def}
g_{S_h}^*:=(\Phi_h)_*\,g_{\Omega_\alpha},
\end{equation}
that is, the unique metric on \(S_h\) whose pullback is
\begin{equation}\label{eq:isometry-density}
(\Phi_h)^*g_{S_h}^*=g_{\Omega_\alpha}.
\end{equation}
We write \(\lambda_{S_h}^*\) for its density and \(k_{S_h}^*\) for the induced distance.
For \(w=u+iv\in S_h\) set
\begin{equation}\label{eq:Theta-def}
\Theta(w):=\frac{\alpha}{2h}\,\ed_{S_h}(w)=\frac{\alpha}{2h}\big(h-|v|\big),
\end{equation}
so that \(\Theta(\Phi_h z)=\theta\) for \(z\in E\) and
\(\Theta(\Phi_h z)=\alpha-\theta\) for \(z\in F\). By \eqref{eq:pushforward-def},
for \(w=\Phi_h(re^{i\theta})\) with \(z=re^{i\theta}\in E\),
\[
\lambda_{S_h}^*(w)
=\lambda_{\Omega_\alpha}(z)\,\bigl|(\Phi_h^{-1})'(w)\bigr|
=\frac{1}{r\sin\theta}\cdot\frac{\alpha r}{2h}
=\frac{\alpha}{2h\sin\theta},
\]
and the same computation on \(F\) (with \(\theta\) replaced by
\(\alpha-\theta\)) gives the uniform expression
\begin{equation}\label{eq:corrected-density}
\lambda_{S_h}^*(w)=\frac{\alpha}{2h}\cdot\frac{1}{\sin\Theta(w)} .
\end{equation}
Comparing \eqref{eq:corrected-density} with
\(\lambda_{S_h}(w)=1/(h-|v|)\), we obtain
\begin{equation}\label{eq:correction-ratio}
\frac{\lambda_{S_h}^*(w)}{\lambda_{S_h}(w)}
=\frac{\Theta(w)}{\sin\Theta(w)}
=\frac{\theta}{\sin\theta}.
\end{equation}
Since \(\Phi_h\) is conformal, \eqref{eq:two-densities} already gives the
factor \(\sin\theta/\theta\) directly, and the Christoffel computation is a
consistency check. The pushforward \eqref{eq:corrected-metric-def} removes
exactly this factor. By definition
\eqref{eq:isometry-density} is the statement that
\begin{equation}\label{eq:isometry}
\Phi_h:\ (\Omega_\alpha,\ k_{\Omega_\alpha})\ \longrightarrow\ (S_h,\ k_{S_h}^*)
\end{equation}
is an isometry, and the substantive content is the comparison
\eqref{eq:k-compare} of \(k_{S_h}^*\) with the quasihyperbolic metric
\(k_{S_h}\) of the strip. Finally, we conclude that \(\Phi_h\) maps the quasihyperbolic geodesics of
\(\Omega_\alpha\) bijectively onto the geodesics of \(k_{S_h}^*\) with preserving
lengths. Moreover, the classification of quasihyperbolic geodesics of \(\Omega_\alpha\)
in Theorem~\ref{thm:linden-angle-cases} corresponds to the cases of geodesics of
\(k_{S_h}^*\), including the case structure, the tangency points, the medial-axis
segments, and the \(C^1\)-smoothness at the junction points.
\end{nonsec}

\begin{nonsec}{\bf Quasi-isometry with the quasihyperbolic metric of the strip.}
The correction factor in \eqref{eq:corrected-density} satisfies
\begin{equation}\label{eq:correction-bounds}
1\ \le\ \frac{\Theta}{\sin\Theta}\ \le\ \frac{1}{q_\alpha},\qquad
q_\alpha:=\frac{\sin\frac\alpha2}{\frac\alpha2},
\end{equation}
because \(x/\sin x\) is increasing on \((0,\pi/2]\) and \(\Theta\in(0,\alpha/2]\).
Hence,
\begin{equation}\label{eq:density-comparison}
\lambda_{S_h}\ \le\ \lambda_{S_h}^*\ \le\ \frac{1}{q_\alpha}\,\lambda_{S_h},
\end{equation}
and therefore
\begin{equation}\label{eq:k-compare}
k_{S_h}(p,q)\ \le\ k_{S_h}^*(p,q)\ \le\ \frac{1}{q_\alpha}\,k_{S_h}(p,q),
\qquad p,q\in S_h .
\end{equation}
Combining \eqref{eq:isometry} with \eqref{eq:k-compare} yields the two-sided estimates
\begin{equation}\label{eq:quasiisometry}
q_\alpha\,k_{\Omega_\alpha}(x,y)\ \le\ k_{S_h}\bigl(\Phi_h(x),\Phi_h(y)\bigr)\ \le\ k_{\Omega_\alpha}(x,y),
\qquad x,y\in\Omega_\alpha .
\end{equation}
Following \cite[p.~36]{hariri2020conformally}, an \(L\)-quasi-isometry is an \(L\)-bilipschitz homeomorphism between
metric spaces, \eqref{eq:quasiisometry} shows that \(\Phi_h\) is a
\((1/q_\alpha)\)-quasi-isometry between \((\Omega_\alpha,k_{\Omega_\alpha})\) and
\((S_h,k_{S_h})\). Equality in the lower bound of \eqref{eq:quasiisometry} is attained when
both points lie on the medial axis, by Corollary~\ref{cor:medial-axis-length}.
The ratio \(\lambda_{S_h}^*/\lambda_{S_h}=\Theta/\sin\Theta\) tends to \(1\)
as the point approaches the boundary rays.

\begin{cor}\label{cor:medial-axis-length}
Let \(x=r_1 e^{i\alpha/2}\) and \(y=r_2 e^{i\alpha/2}\) be two points of \(\bisec\) with \(0<r_1<r_2\). The
quasihyperbolic lengths of the segment \([x,y]\subset\bisec\) and of its
image \([\Phi_h(x),\Phi_h(y)]\subset\mathcal{M}\) satisfy
\[
\frac{\ell_{k_{S_h}}\bigl([\Phi_h(x),\Phi_h(y)]\bigr)}
{\ell_{k_{\Omega_\alpha}}\bigl([x,y]\bigr)}
=\frac{2}{\alpha}\sin\frac\alpha2=q_\alpha .
\]
\end{cor}

\begin{proof}
On the medial axis \(\bisec\) the distance to the boundary is
\(\ed_{\Omega_\alpha}(re^{i\alpha/2})=r\sin\frac\alpha2\), so by
\eqref{eq:qh-density} the quasihyperbolic density restricted to \(\bisec\)
is \(\lambda_{\Omega_\alpha}(r)=\frac{1}{r\sin(\alpha/2)}\), and
\[
\ell_{k_{\Omega_\alpha}}\bigl([x,y]\bigr)
=\int_{r_1}^{r_2}\frac{dr}{r\sin\frac\alpha2}
=\frac{1}{\sin\frac\alpha2}\ln\frac{r_2}{r_1}.
\]
On the other hand, the medial axis \(\mathcal{M}\) of \(S_h\) lies between the
two boundary lines, so \(\ed_{S_h}(w)=h\) on \(\mathcal{M}\), and the quasihyperbolic
density is the constant \(\lambda_{S_h}=1/h\) there. The image points have
\(u\)-coordinates \(W_j=\frac{2h}{\alpha}\ln r_j\) (\(j=1,2\)) and lie on
\(\mathcal{M}\), hence
\[
\ell_{k_{S_h}}\bigl([\Phi_h(x),\Phi_h(y)]\bigr)
=\int_{W_1}^{W_2}\frac{1}{h}\,du
=\frac{W_2-W_1}{h}
=\frac{2}{\alpha}\ln\frac{r_2}{r_1}.
\]
After comparing the two lengths, we obtain the ratio
\(\frac{2}{\alpha}\sin\frac\alpha2=q_\alpha\).
\end{proof}

\begin{rem}
    Since \([x,y]\) and \([\Phi_h(x),\Phi_h(y)]\) are the quasihyperbolic geodesics
between their endpoints (Case~1 of \cite{Linden} and
Lemma~\ref{lem:geodesic-on-medial-axis-strip}, respectively), the same ratio
holds for the distances \(k_{S_h}(\Phi_h(x),\Phi_h(y))\) and
\(k_{\Omega_\alpha}(x,y)\); in other words, equality is attained in the lower
bound of \eqref{eq:quasiisometry}.
\end{rem}

In conclusion, quasihyperbolic geodesics of \(\Omega_\alpha\) are mapped to
\((1/q_\alpha)\)-quasigeodesics of \(S_h\). Since \(q_\alpha\to1\) as
\(\alpha\to0\), the correspondence becomes asymptotically exact in thin angle
domains.
\end{nonsec}
    % ========================================
    
    \section[Coordinate Mapping]{Coordinate Mapping \( \Psi:\Omega_\alpha \to S_h\)}
    \label{sec:coordinate-mapping}
    
    In the previous section, we showed that the conformal mapping \(\Phi_h\) realizes a
    quasi-isometry between \((\Omega_\alpha,k_{\Omega_\alpha})\) and
    \((S_h,k_{S_h})\). However, the case structure of the quasihyperbolic geodesics between those two domains is still not preserved. Therefore, we need to construct the mapping \(\Psi\) that
    exactly makes the case structure correspond.
    
    \begin{nonsec}{\bf Construction of \(\Psi\).}
    We require \(\eta>0\), \(V(0)=-h\), \(V(\alpha/2)=0\), \(V(\alpha)=h\) and \(V\)
    strictly increasing. We want to build \(\Psi\) of the product form
    \begin{equation}\label{eq:Psi-ansatz}
    \Psi(re^{i\theta})=\bigl(\eta\ln r,\ V(\theta)\bigr),\qquad 0<\theta<\alpha ,
    \end{equation}
    It is a map whose two coordinate functions depend on one polar variable
    separately. By observation, \(\Psi\) sends every ray \(\{\theta=\mathrm{const}\}\) onto the horizontal
    line \(\{v=V(\theta)\}\) and every circle \(\{r=\mathrm{const}\}\) onto the
    vertical line \(\{u=\eta\ln r\}\).
    
    According to our requirement, the function \(V\) is determined by requiring that the tangency structures of
    the two domains correspond. For \(z=re^{i\theta}\in E\), let \(z_1(z) = \mathcal{C}_l\cap\bisec\) and \(z_2(z) = \mathcal{C}_s\cap\bisec\) be the tangency points of the large and small tangent circles of \(z\) (Theorem~\ref{thm:linden-angle-cases}, 
    \cite[Lemma~4.1]{Linden}).
    They lie at the radii
    \begin{equation}\label{eq:tangent-radii}
    |z_1(z)|=\frac{r(\cos\theta+s)}{\cos\frac\alpha2}=r\sqrt{\Lambda(\theta)},\qquad
    |z_2(z)|=\frac{r(\cos\theta-s)}{\cos\frac\alpha2}=\frac{r}{\sqrt{\Lambda(\theta)}},
    \end{equation}
    where
    \begin{equation}\label{eq:A-def}
    \Lambda(\theta)=\frac{\cos\theta+s}{\cos\theta-s},\qquad
    s=\sqrt{\cos^2\theta-\cos^2\tfrac\alpha2},
    \qquad\text{and}\qquad
    (\cos\theta+s)(\cos\theta-s)=\cos^2\tfrac\alpha2 .
    \end{equation}
    On the strip side, for \(p=(u,v)\in F_1\) the tangent circles \(c(p)\), \(C(p)\)
    of Lemma~\ref{lem:tangent-point} meet \(\mathcal{M}\) at \(u-\tau(v)\) and \(u+\tau(v)\),
    where
    \begin{equation}\label{eq:tau-def}
    \tau(v)=\sqrt{-v(v+2h)},\qquad -h<v<0
    \qquad(\tau(v)=\sqrt{v(2h-v)}\ \text{ for } 0<v<h).
    \end{equation}
    We require that the right tangency point of \(\Psi(z)\) is the image of the large
    tangency point of \(z\):
    \begin{equation}\label{eq:Psi-requirement}
    \eta\ln r+\tau(V(\theta))=\eta\ln|z_1(z)|=\eta\ln r+\frac \eta2\ln \Lambda(\theta),
    \end{equation}
    that is,
    \begin{equation}\label{eq:tau-V}
    \tau(V(\theta))=\frac \eta2\ln \Lambda(\theta),\qquad 0<\theta<\frac\alpha2 .
    \end{equation}
    The boundary condition \(V(0)=-h\) fixes \(\eta\). Since
    \(\Lambda(0)=\frac{1+\sin(\alpha/2)}{1-\sin(\alpha/2)}\), we have
    \(\ln \Lambda(0)=2t_0\) where \(t_0=\mathrm{artanh}\bigl(\sin\frac\alpha2\bigr)\), and
    \begin{equation}\label{eq:Psi-c}
    h=\tau(-h)=\frac{\eta}{2}\ln \Lambda(0) = \eta \, t_0,
    %c=\frac{h}{\mathrm{artanh}\bigl(\sin\frac\alpha2\bigr)} .
    \end{equation}
    and thus \(\eta=h/t_0.\)
    Solving \eqref{eq:tau-V} for \(V\), we obtain the increasing branch
    \begin{equation}\label{eq:Psi-V}
    V(\theta)=-h+h\sqrt{1-\bigg(\frac{\ln \Lambda(\theta)}{\ln \Lambda(0)}\bigg)^2},\qquad
    0\le\theta\le\frac\alpha2 ,
    \end{equation}
    extended to \([\alpha/2,\alpha]\) by the symmetry \(V(\theta)=-V(\alpha-\theta)\).
    In summary,  \eqref{eq:Psi-ansatz}--\eqref{eq:Psi-V} define \(\Psi\).
    \end{nonsec}

    %\textbf{check the formula here}
    \begin{nonsec}{\bf Basic properties of \(\Psi\).} We record the following properties of \(\Psi\), which are used below.
\begin{enumerate}
\item[\rm(i)] The map \(u=\eta\ln r\) is a bijection
\((0,\infty)\to\mathbb R\) and \(V\) is a strictly increasing homeomorphism
\([0,\alpha]\to[-h,h]\), so \(\Psi\) is a homeomorphism of \(\Omega_\alpha\) onto
\(S_h\) mapping \(E\to F_1\), \(\bisec\to\mathcal{M}\), and \(F\to F_2\).

\item[\rm(ii)]  \(V\) is \(C^1\) on \([0,\alpha]\). On
\((0,\alpha)\setminus\{\alpha/2\}\) its derivative is
\begin{equation}\label{eq:V-derivatives}
V'(\theta)=\frac{2h\sin(\theta) \ln \big(\Lambda(\theta)\big)}
{\sqrt{\cos^2\theta-\cos^2\frac\alpha2}\ \bigl(\ln \Lambda(0)\bigr)^2
\sqrt{1-\bigl(\frac{\ln \Lambda(\theta)}{\ln \Lambda(0)}\bigr)^2}}>0,
\end{equation}
and \(V'\) extends continuously to the endpoints, with
\[
V'(0)=\frac{h}{\sqrt{\sin(\frac\alpha2)\,\mathrm{artanh}\bigl(\sin\frac\alpha2\bigr)}},\qquad
V'\Bigl(\frac\alpha2\Bigr)=\frac{h\tan\frac\alpha2}{\bigl(\mathrm{artanh}(\sin\frac\alpha2)\bigr)^2} .
\]
Thus \(\Psi\) is a \(C^1\) diffeomorphism off the bisector and \(C^1\) across it,
with \(V'\ne0\) everywhere.

\item[\rm(iii)] On \(E\) the pulled-back metric is
\begin{equation}\label{eq:Psi-pullback}
\Psi^*g_{S_h}
=\frac{\eta^2(d\ln r)^2+V'(\theta)^2\,(d\theta)^2}{(h+V(\theta))^2},
\end{equation}
and on \(F\) the same formula holds with \(h-V(\theta)\) in the denominator.
On \(E\) we have \(g_{\Omega_\alpha}=((d\ln r)^2+(d\theta)^2)/\sin^2\theta\),
so \(\Psi^*g_{S_h}\) is conformal to \(g_{\Omega_\alpha}\) on \(E\) if and
only if \(\eta^2=V'(\theta)^2\) for every \(\theta\in(0,\alpha/2)\). Since
\(V'>0\), this means \(V'\equiv\eta\). If \(V'\equiv\eta\), then
\(V(\theta)=-h+\eta\theta\), and \(V(\alpha/2)=0\) gives \(\eta=2h/\alpha\).
On the other hand \(\eta=h/t_0<2h/\alpha\), because
\(t_0=\mathrm{artanh}\bigl(\sin\frac\alpha2\bigr)>\frac\alpha2\). This
contradiction shows that \(\Psi\) is not conformal.

\item[\rm(iv)]  Let \(\mathcal{K}\) be a circle through
\(z\in E\) orthogonal to the ray \(\theta=0\) and tangent to \(\bisec\),
with center \((b,0)\) and radius \(b\sin\frac\alpha2\), so that its points
satisfy \(r=b(\cos\theta\pm s)\). By \eqref{eq:A-def}, \eqref{eq:tau-V},
\eqref{eq:Psi-V} and \eqref{eq:Psi-c},
\[
\bigl(u-\eta\ln\bigl(b\cos\tfrac\alpha2\bigr)\bigr)^2+(v+h)^2
=\frac{\eta^2}{4}\bigl(\ln \Lambda(\theta)\bigr)^2
+h^2\Bigl(1-\Bigl(\frac{\ln \Lambda(\theta)}{\ln \Lambda(0)}\Bigr)^2\Bigr)
=h^2,
\]
that is, since \(v+h\ge0\) on \(E\), the arc \(\Psi(\mathcal{K}\cap\Omega_\alpha)\) is
the upper half of the circle with center
\((\eta\ln(b\cos\frac\alpha2),-h)\) and radius \(h\). Hence \(\Psi\) maps
the arcs of the tangent circles of \(\Omega_\alpha\) that lie in
\(\Omega_\alpha\) onto the arcs of the tangent circles of \(S_h\) that lie
in \(S_h\).
\end{enumerate}
\end{nonsec}
    
    \begin{defn}[The geodesic equation solver]\label{def:solver}
For \(x,y\in\Omega_\alpha\), the quasihyperbolic geodesic
\(J_{k_{\Omega_\alpha}}[x,y]\) is obtained by the following procedure,
denoted \(\cG_{\Omega_\alpha}(x,y)\):
\begin{enumerate}
\item[(i)] \emph{Case selection.} According to the classification of \cite{Linden}, the case is decided from the tangent-circle
data: whether \(x,y\in\bisec\), whether \(|x|=|y|\), and whether
\(|z_1(y)|\ge|z_2(x)|\).
\item[(ii)] \emph{Solving the boundary value problems.} On each smooth arc the
geodesic equations \eqref{eq:polar-qh-geodesic-r}--\eqref{eq:polar-qh-geodesic-theta}
are solved as a two-point boundary value problem, with the two endpoints of the
arc as boundary conditions. In the single-contact case the junction point is not given by the
tangent-circle data. It is the unique point \(z\in[z_1,z_2]\) of Case 5 in
\cite{Linden} at which the two circles are tangent to each other, and it is
determined by solving this tangency condition in one variable.
\item[(iii)] \emph{Concatenation.} In the touching case the arcs are
concatenated with the medial-axis segment, the junction conditions being the
tangency to the medial axis, i.e.\ the vanishing of \(\dot\theta\) at the junction
points; the output is a \(C^1\) curve.
\end{enumerate}
By the classification of \cite{Linden} the output is the quasihyperbolic
geodesic: \(\cG_{\Omega_\alpha}(x,y)=J_{k_{\Omega_\alpha}}[x,y]\). The solver
\(\cG_{S_h}(p,q)\) for the strip is defined analogously, using the geodesic
equations of the strip metric and the classification of
Theorem~\ref{thm:geodesics-strip-classification}. In Case (v)(b) the junction point is the root of the cubic
\eqref{eq:strip_case_5_cubic}, computed as in Lemma~\ref{lem:strip_case_5}.
\end{defn}

\begin{thm}[Structure correspondence under \(\Psi\)]\label{thm:structure-correspondence}
Let \(x,y\in\Omega_\alpha\) with \(|y|\le|x|\), let \(z_1=z_1(y)=\mathcal{C}_l(y)\cap\bisec\) and
\(z_2=z_2(y)=\mathcal{C}_s(x)\cap\bisec\), and set \(X=\Psi(x)\), \(Y=\Psi(y)\in S_h\). Then the
case of \(J_{k_{\Omega_\alpha}}[x,y]\) in the classification of \cite{Linden}
corresponds to the case of \(J_{k_{S_h}}[X,Y]\) in
Theorem~\ref{thm:geodesics-strip-classification}:
\begin{enumerate}
\item[\rm(i)] \(x,y\in\bisec\) if and only if \(X,Y\in\mathcal{M}\);
\item[\rm(ii)] \(|x|=|y|\) if and only if \(X,Y\) lie on a common vertical line;
\item[\rm(iii)] for \(x,y\in E\),
\(\Re w_Y^R- \Re w_X^L=\eta\ln\frac{|z_1|}{|z_2|}\), so the touch/no-touch decisions coincide;
\item[\rm(iv)] for \(x\in E\), \(y\in F\), the strip geodesic contains a
medial-axis segment if and only if \(|z_1|\le|z_2|\), and meets \(\mathcal{M}\) in a
single point, where the two arcs are tangent to each other, if and only if
\(|z_1|\ge|z_2|\). At \(|z_1|=|z_2|\) the segment degenerates to a single
point and the two descriptions coincide.
\end{enumerate}
\end{thm}

\begin{proof}
By \eqref{eq:tau-V} and \eqref{eq:tangent-radii}, for \(z=re^{i\theta}\in E\),
\[
\Re w^R_{\Psi(z)}=\eta\ln r+\tau(V(\theta))
=\eta\ln r+\frac \eta2\ln \Lambda(\theta)
=\eta\ln\bigl(r\sqrt{\Lambda(\theta)}\bigr)=\eta\ln|z_1(z)|,
\]
and similarly \(\Re w^L_{\Psi(z)}=\eta\ln|z_2(z)|\); the same identities hold on \(F\)
by the symmetry \(V(\theta)=-V(\alpha-\theta)\). Hence every case condition of the
strip is the same comparison \(|z_1|\lessgtr|z_2|\) as in \cite{Linden}, which
proves (i)--(iv). At a tangency point of an arc the tangent is along the ray, so
\(\dot\theta=0\) at the tangency point, and then
\(\dot v=V'(\theta)\,\dot\theta=0\) at that point. Therefore the image arc is
tangent to the medial axis, which proves the
preservation of the \(C^1\)-smoothness at the junction points.

In the touching cases the arcs are tangent circles; by property (iv) of \(\Psi\) they are mapped
onto the strip tangent circles, which are exactly the arcs of the strip geodesic
in the touching case, while the medial-axis segment is mapped onto the
medial-axis segment. The uniqueness of the strip geodesic in each case
(Theorem~\ref{thm:geodesics-strip-classification}) yields the asserted
equalities.

Finally, in case (ii) the vertical segment joining \(X,Y\) is the
\(k_{S_h}\)-geodesic: since \(\ed_{S_h}\) depends only on \(v\), every curve
\(\gamma\) joining \(X,Y\) satisfies
\[
\ell_{k_{S_h}}(\gamma)\ge\int\frac{|dv|}{\ed_{S_h}},
\]
with equality only for that
vertical segment.
\end{proof}

\begin{rem}\label{rem:structure-consequences}
We have
\(\Psi\bigl(J_{k_{\Omega_\alpha}}[x,y]\bigr)=J_{k_{S_h}}[X,Y]\) in cases (i), (ii),
in the touching subcase of (iii), where \(\Psi(z_1)=w_Y^R\) and
\(\Psi(z_2)=w_X^L\), and in the first subcase of (iv). In the no-touch subcase of
(iii) the image is a curve in \(F_1\) joining \(X,Y\), not a \(k_{S_h}\)-geodesic
in general; in the second subcase of (iv) the \(C^1\) meeting on \(\mathcal{M}\) is
preserved, but the meeting point need not coincide with the root of the cubic
equation in Theorem~\ref{thm:geodesics-strip-classification}.
\end{rem}

\begin{nonsec}{\bf \(\Psi\) as a quasi-isometry.}
By \eqref{eq:Psi-pullback}, the pullback metric of \(S_h\) and the
quasihyperbolic metric of \(\Omega_\alpha\) are given on \(E\) by
\[\Psi^*g_{S_h}=\frac{\eta^2(d\ln r)^2+(V')^2\,(d\theta)^2}{(h+V)^2} \text{ and }
g_{\Omega_\alpha}=\frac{(d\ln r)^2+(d\theta)^2}{\sin^2\theta}.\]
The two stretch factors of \(d\Psi\) are therefore
\begin{equation}\label{eq:Psi-stretches}
R_{\mathrm{rad}}(\theta)=\frac{\eta\sin\theta}{h+V},\qquad
R_{\mathrm{ang}}(\theta)=\frac{V'(\theta)\sin\theta}{h+V}.
\end{equation}
The same formulas hold on \(F\) by the symmetry \(V(\theta)=-V(\alpha-\theta)\),
so the estimates below hold on all of \(\Omega_\alpha\).

We estimate the stretch factors from below and above. Set
\(t_0=\mathrm{artanh}\bigl(\sin\frac\alpha2\bigr)\) and
\(m=\sin(\frac\alpha2)/t_0\), so that \(\eta=h/t_0\) by \eqref{eq:Psi-c}.
Let \(\mu\in[0,1]\) be determined by \(\ln \Lambda(\theta)=2t_0\mu\).
By \eqref{eq:A-def} we have
\((\cos\theta+s)(\cos\theta-s)=\cos^2\frac\alpha2\) and
\(e^{t_0\mu}=\frac {\cos(\theta)+s} {\cos\frac\alpha2}\), which give
\(\cos\theta=\cos(\frac\alpha2)\cosh(t_0\mu)\),
\(s=\cos(\frac\alpha2)\sinh(t_0\mu)\), and
\[\sin\theta=\tfrac{1}{\cosh t_0}\sqrt{\sinh^2t_0-\sinh^2(t_0\mu)}.\]
Substituting these identities into \eqref{eq:Psi-stretches} gives
\begin{equation}\label{eq:Psi-stretches-q}
R_{\mathrm{rad}}=\frac{\sqrt{\sinh^2t_0-\sinh^2(t_0\mu)}}{t_0\cosh t_0\sqrt{1-\mu^2}},\qquad
R_{\mathrm{ang}}=\frac{\mu\,(\sinh^2t_0-\sinh^2(t_0\mu))}{t_0\cosh (t_0)\,\sinh(t_0\mu)\,(1-\mu^2)} .
\end{equation}
Since \(\sinh\) is convex and vanishes at \(0\), we have
\(\sinh(t_0\mu)\le \mu\sinh t_0\). By \eqref{eq:Psi-stretches-q} this gives
\begin{equation}\label{eq:stretch-lower}
R_{\mathrm{rad}}\ \ge\ \frac{\sinh t_0}{t_0\cosh t_0}=m,\qquad
R_{\mathrm{ang}}\ \ge\ \frac{\mu\sinh t_0}{\sinh(t_0\mu)}\,m\ \ge\ m .
\end{equation}

For the upper bound of \(R_{\mathrm{rad}}\) we consider the function
\(H(\mu)=(1-\mu^2)\,t_0\sinh t_0\cosh t_0-(\sinh^2t_0-\sinh^2(t_0\mu))\).
It satisfies \(H(1)=0\) and
\(H'(\mu)=t_0\bigl(\sinh(2t_0\mu)-\mu\sinh(2t_0)\bigr)\le0\), again by convexity
of \(\sinh\), so \(H(\mu)\ge0\) on \([0,1]\). By \eqref{eq:Psi-stretches-q}
this gives
\[
R_{\mathrm{rad}}\le\sqrt{\frac{\tanh t_0}{t_0}}=\sqrt m\le1.
\]
The same inequality \(H(\mu)\ge0\), again together with
\eqref{eq:Psi-stretches-q}, gives
\[
R_{\mathrm{ang}}\le\frac{\mu\sinh t_0}{\sinh(t_0\mu)}\le\frac{\sinh t_0}{t_0}
=\frac{m}{\cos\frac\alpha2},
\] where the last step uses
\(\cosh t_0=1/\cos\frac\alpha2\). The function
\(\mu\mapsto \mu\sinh (t_0)/\sinh(t_0\mu)\) is decreasing on \((0,1]\), since its
derivative has the sign of \(\tanh(t_0\mu)-t_0\mu\), which is non-positive.

Let \(N_\alpha\) be the maximum of \(R_{\mathrm{ang}}\) on \([0,\alpha/2]\),
where \(R_{\mathrm{ang}}\) is extended continuously to the endpoints by
\(R_{\mathrm{ang}}(0)=1\) and
\[R_{\mathrm{ang}}(\alpha/2)=\frac{\sin^2\frac\alpha2}{\cos(\frac\alpha2)\,
\mathrm{artanh}^2\bigl(\sin\frac\alpha2\bigr)}.\]
This maximum exists and satisfies \(N_\alpha\le m/\cos\frac\alpha2\).
In particular \(N_\alpha\ge1\), and since \(m<1\) we have
\(\sqrt m<1\). By \eqref{eq:stretch-lower} and the estimates above we have
proved
\begin{equation}\label{eq:stretch-bounds}
m\ \le\ R_{\mathrm{rad}}(\theta),\ R_{\mathrm{ang}}(\theta)\ \le\ N_\alpha .
\end{equation}
The radial stretch on the bisector is
\(R_{\mathrm{rad}}(\alpha/2)=\frac{\eta\sin\frac\alpha2}{h}=m\).
Also \(R_{\mathrm{ang}}(\theta)\to1\) as \(\theta\to0\).
Consequently every curve \(\gamma\subset\Omega_\alpha\) satisfies
\(m\,\ell_{\Omega_\alpha}(\gamma)\le\ell_{S_h}(\Psi(\gamma))
\le N_\alpha\,\ell_{\Omega_\alpha}(\gamma)\), and taking the infimum over all
curves joining \(x\) and \(y\) gives

\begin{equation}\label{eq:Psi-quasiisometry}
m\,k_{\Omega_\alpha}(x,y)\ \le\ k_{S_h}\bigl(\Psi(x),\Psi(y)\bigr)\ \le\ N_\alpha\,k_{\Omega_\alpha}(x,y)
\end{equation}
for all \(x,y\in\Omega_\alpha\).

In the terminology of \cite[p.~36]{hariri2020conformally}, a map between
metric spaces is a quasi-isometry with constant \(L\) if it is a
bi-Lipschitz homeomorphism with constant \(L\). By
\eqref{eq:Psi-quasiisometry} the map \(\Psi\) is \(N_\alpha\)-Lipschitz and
\(\Psi^{-1}\) is \((1/m)\)-Lipschitz. Thus \(\Psi\) is a
\(\max\{N_\alpha,1/m\}\)-quasi-isometry. As \(\alpha\to0\), both constants
tend to \(1\), so \(\Psi\) tends to an isometry.

The lower constant \(m\) is optimal. Let \(x=r_1e^{i\alpha/2}\) and
\(y=r_2e^{i\alpha/2}\) be two points of \(\bisec\) with \(0<r_1<r_2\).
By Case (i) of Theorem~\ref{thm:linden-angle-cases} the segment \([x,y]\) is the
quasihyperbolic geodesic in \(\Omega_\alpha\), and by
Lemma~\ref{lem:geodesic-on-medial-axis-strip} its image
\([\Psi x,\Psi y]\subset\mathcal{M}\) is the quasihyperbolic geodesic in \(S_h\).
Along \(\bisec\) the radial stretch is \(R_{\mathrm{rad}}(\alpha/2)=m\),
so
\[
k_{S_h}(\Psi x,\Psi y)
=\int_{r_1}^{r_2}\frac{\eta\,dr}{h\,r}
=\frac1{t_0}\ln\frac{r_2}{r_1}
=\frac{m}{\sin\frac\alpha2}\ln\frac{r_2}{r_1}
=m\,k_{\Omega_\alpha}(x,y).
\]
Thus the constant \(m\) in \eqref{eq:Psi-quasiisometry} cannot be improved,
and the Lipschitz constant of \(\Psi^{-1}\) is exactly \(1/m\). For
\(\Phi_h\) the constant \(q_\alpha\) in \eqref{eq:quasiisometry} is optimal by
Corollary~\ref{cor:medial-axis-length}, so the bi-Lipschitz constant of
\(\Phi_h\) is exactly \(1/q_\alpha\). Since
\(\mathrm{artanh}(\sin x)>x\) for \(0<x<\pi/2\), we have \(t_0>\frac\alpha2\),
hence \(m<q_\alpha\) and \(1/m>1/q_\alpha\). Consequently the bi-Lipschitz
constant of \(\Psi\), which is at least \(1/m\), is strictly larger than the
bi-Lipschitz constant \(1/q_\alpha\) of \(\Phi_h\).
\end{nonsec}

\section{Conclusions}

In this paper, we have built an approach for studying geodesics of hyperbolic type metrics through application of geodesic equations arising from differential geometry. We have demonstrated that this approach is workable for several interesting problems in this setting and it can lead to new insight in questions concerning theoretical properties of quasihyperbolic metrics such as the bifurcation property of geodesics. We have also derived new characterizations for quasihyperbolic geodesics in strip domains following the approach of Lind\'en used in \cite{Linden} for the case of angle domains.

Although this paper focuses on theoretical properties of the metrics, some of the results have benefited from experimental analysis based on our earlier numerical investigation \cite{gao2026shortest}. The approach taken in the present paper can also be further developed into a highly efficient algorithm for numerical approximation of geodesics that is applicable both in plane and space settings. The experimental work is not within the scope of this paper, but it will be separately published by the same authors in near future.

\subsection*{Acknowledgments}
S.G. and A.R. were supported by Natural Science Foundation of Guangdong Province (No. 2024A1515010467), Li Ka~Shing Foundation GTIIT-STU Joint Research Grant (No. 2024LKSFG06), and GTIIT Education Foundation.
    
    \medskip
    
    %%%%%%%%%%%%%%%%%%%%%%%%%%%%%%%%%%%%%%%%%%%%%%%%%%%%%%%
    \bibliographystyle{siam}
    
    %\bibliography{references}

    \end{document}